\documentclass[11pt,a4paper]{article}
\usepackage[T1]{fontenc}
\usepackage[utf8]{inputenc}
\usepackage{lmodern}
\usepackage{amsmath,amssymb,amsthm,mathtools,bm}
\usepackage{graphicx,booktabs,array}
\usepackage{natbib}
\usepackage{microtype}
\usepackage{setspace}
\usepackage{geometry}
\usepackage{caption}
\usepackage[colorlinks=true,
            linkcolor=blue,
            citecolor=blue,
            urlcolor=blue]{hyperref}

\hypersetup{pdftitle={Estimating a Short Autoregression with Longer Auxiliary Series},pdfauthor={Benjamin Bobbia and Youssef Esstafa}}
\newtheorem{assumption}{Assumption}[section]
\newtheorem{theorem}[assumption]{Theorem}
\newtheorem{proposition}[assumption]{Proposition}
\newtheorem{corollary}[assumption]{Corollary}
\newtheorem{lemma}[assumption]{Lemma}
\theoremstyle{remark}
\newtheorem{remark}[assumption]{Remark}

\newcommand{\E}{\mathbb{E}}

\newcommand{\Var}{\operatorname{Var}}
\newcommand{\Cov}{\operatorname{Cov}}
\newcommand{\op}{\mathrm{op}}
\newcommand{\tr}{\operatorname{tr}}
\newcommand{\R}{\mathbb{R}}
\newcommand{\ind}{\mathbf 1}
\newcommand{\Gp}{\Gamma_X}
\newcommand{\Sg}{\Sigma_\eta}
\newcommand{\se}{\sigma_\varepsilon^2}
\newcommand{\sx}{\sigma_X^2}

\title{\bfseries
Estimating a Short Autoregression\\[2pt] with Longer Auxiliary Series}

\author{
\begin{tabular}{c}
\large Benjamin Bobbia\\[5pt]
\small Département d'Ingénierie des Systèmes Complexes\\
\small Fédération ONERA ISAE--SUPAERO ENAC\\
\small Université de Toulouse, Toulouse, France\\[4pt]
\small \href{mailto:benjamin.bobbia@isae-supaero.fr}{\texttt{benjamin.bobbia@isae-supaero.fr}}
\end{tabular}
\and
\begin{tabular}{c}
\large Youssef Esstafa\\[5pt]
\small Le Mans Université\\
\small Institut du Risque et de l'Assurance\\
\small Laboratoire Manceau de Mathématiques, F-72000 Le Mans, France\\[4pt]
\small \href{mailto:youssef.esstafa@univ-lemans.fr}{\texttt{youssef.esstafa@univ-lemans.fr}}
\end{tabular}
}

\date{}

\begin{document}
\maketitle

\vspace{-1.4em}
\begin{abstract}
Can a long auxiliary series improve estimation of a short autoregression when their coefficients differ? With one auxiliary series, using residuals fitted on its full history strictly improves asymptotic precision whenever the innovations are correlated. With two series fitted separately, the variance can be arbitrarily large relative to target-only least squares. We bound this loss in terms of the condition number of the auxiliary innovation correlation matrix. Fitting the auxiliary equations together guarantees a strict gain for any fixed number of sources whose innovations explain part of the target shock. We quantify the additional precision from including the target equation and recover the joint covariance with a single feasible generalized least-squares fit. The comparisons allow non-Gaussian innovations. An application to quarterly GDP growth examines both estimated persistence and same-quarter prediction.
\end{abstract}

\section{Introduction}
Suppose a statistical agency has twenty years of quarterly observations on an established indicator and five years on a newer one. Its aim is to estimate the persistence of the newer series. The two indicators may have quite different persistence, so pooling their autoregressive coefficients has little justification. Yet a shock that moves the newer indicator today may also move the established one. If the unexpected part of the established indicator were observed, it could be used to remove some of the noise in the equation for the newer one. In practice that unexpected part is a fitted residual. How much precision is lost in replacing an innovation by a residual, and can the loss exceed the gain?

There is a simple reason to expect a gain. Write the disturbance in the short series as a linear combination of the auxiliary innovations plus a remainder. The remainder has smaller variance whenever the auxiliary innovations explain any part of the disturbance. There is an equally simple reason for caution. An error in an auxiliary autoregressive coefficient puts a lagged auxiliary observation into every fitted residual. If that lag is correlated with the target lag, some of the error enters the estimated target coefficient. Thus contemporary innovation correlation governs the potential gain, while correlation between the two series' pasts governs the cost of recovering it. Our results compare these two quantities for stable autoregressions whose innovation vectors are independent across dates and may be dependent within a date.

Using correlation between disturbances to estimate equation-specific coefficients goes back to the seemingly unrelated regressions (SUR) of \citet{Zellner1962}. In a particularly close antecedent, \citet{Telser1964} used residuals from other regression equations to estimate an equation of interest. Unequal observation spans are also part of the classical SUR problem. \citet{Schmidt1977} derived estimators for unbalanced equations; \citet{Conniffe1985} showed that unequal spans can break the equivalence between equationwise and system estimation even when the explanatory variables are common. The simulations of \citet{Baltagi1989} further distinguished the benefit of extra observations for estimating the disturbance covariance from their benefit for estimating regression coefficients. In our setting the joint estimator is precisely feasible SUR on the observed dates. The question left by that representation is how much is lost if the practitioner first fits the auxiliary dynamics, reconstructs the innovations and then fits just the target equation. Because the regressors are lags of the very series whose shocks are correlated, their covariances obey restrictions that allow a sharp distinction between one and several sources.

Other approaches to unequal histories emphasize which parts of a multivariate model can use the extra dates. \citet{Stambaugh1997} showed how long return histories inform moments of assets with shorter records. \citet{Patton2006} studied multistage estimation when the marginal distributions and their dependence can be estimated on different observation spans. \citet{Lynch2013} developed moment estimators that use the available dates for each moment condition. These contributions make it important to compare procedures that see the same data. We therefore distinguish updating an auxiliary equation with observations on the common dates from using the target equation to estimate the auxiliary coefficients. The two changes have different effects even in a bivariate Gaussian autoregression.

The first result concerns one auxiliary series. Suppose the target is observed on $n$ dates and the auxiliary series on those dates and on $m$ earlier ones. Estimating the auxiliary autoregression on its earlier history adds a variance term proportional to $n/m$; this term can reverse the gain from the correlated shocks. Using all $m+n$ auxiliary observations changes the factor to $n/(m+n)$. Estimation errors from the two stages then share observations, but the score for the target slope is orthogonal to the auxiliary score on their common dates. This is where the projection of the current shock matters. General two-step theory explains why the first stage enters the variance \citep{Pagan1984,Newey1984,MurphyTopel1985}. Here the autoregressive filters also bound the size of that correction. With a single informative source fitted on all dates, the resulting estimator has strictly smaller asymptotic variance than target-only least squares for every linear combination of the target coefficients.

With several sources, the choice of first-stage estimator becomes decisive. Two strongly correlated shocks can enter the target projection with large coefficients of opposite signs. The shocks themselves largely cancel; the errors in reconstructing them need not. We construct stable Gaussian autoregressions in which fitting two source equations separately on their full histories gives an arbitrarily large variance relative to target-only least squares. A bound in terms of the source innovation correlation matrix shows that such unbounded losses require its condition number to diverge. The remedy requires only the source equations: estimate them together by generalized least squares (GLS), then use their residuals in the ordinary target regression. We prove a strict precision gain for any fixed number of sources whenever some linear combination of their innovations is correlated with the target shock. Allowing the target to participate in the joint fit can improve precision further. An explicit covariance difference separates that gain from the gain due to weighting the sources correctly. The comparison uses second moments and remains valid for non-Gaussian shocks under our time-independence and moment assumptions.

The distinction between serial and contemporaneous dependence is familiar in time-series analysis. \citet{Geweke1982} separated instantaneous linear dependence from feedback through the past. \citet{Haugh1976} and \citet{Hong1996} used residual cross-correlations after filtering to test for dependence between series. Here the correlation remaining after filtering determines the precision of an estimated autoregressive coefficient. This also distinguishes the problem from borrowing structure across high-dimensional transition matrices \citep{MaSafikhani2025} and from forecasting related series using shared dynamics or statistical dependence \citep{MullerWatson2026}. Our coefficients may differ freely, and the auxiliary series and the target must share observation dates on which their shocks can be related.

We derive the reconstruction cost first, compare the full-history estimators next, and then give feasible standard errors. Paired simulations include a short persistent target and a two-source model with asymmetric innovations. A quarterly GDP illustration serves a different purpose. Consumption or investment observed in the same quarter may help predict GDP growth, but using only its reconstructed innovation restricts the coefficients on its past values. Comparing with an unrestricted regression makes the empirical cost of that restriction visible.

\section{Model and observation structure}\label{sec:model}
Call the short series the target and each auxiliary series a source. Fix an autoregressive order $p\ge1$ and a number of sources $q\ge1$. The target series $(X_t)$ and auxiliary series $(Y_t^{(r)})$, $1\le r\le q$, satisfy
\begin{align}
 X_t&=a^\top Z_t+\xi_t,& Z_t&=(X_{t-1},\ldots,X_{t-p})^\top,\label{eq:target}\\
 Y_t^{(r)}&=b_r^\top D_{r,t}+\eta_{r,t},&D_{r,t}&=(Y_{t-1}^{(r)},\ldots,Y_{t-p}^{(r)})^\top.\label{eq:source}
\end{align}
The vectors $a,b_r\in\R^p$ need not be related. Put $\eta_t=(\eta_{1,t},\ldots,\eta_{q,t})^\top$ and $U_t=(\xi_t,\eta_t^\top)^\top$.
\begin{assumption}\label{ass:base}
The vectors $(U_t)_{t\in\mathbb Z}$ are independent and identically distributed over time, centered, and $\E\|U_0\|^{4+\delta}<\infty$ for some $\delta>0$. Their covariance satisfies
\begin{equation}\label{eq:cov}
 \E(U_tU_t^\top)=\begin{pmatrix}\sx&\tau^\top\\\tau&\Sg\end{pmatrix},\qquad
 \sx>0,\quad \Sg\succ0,\quad \sx-\tau^\top\Sg^{-1}\tau>0.
\end{equation}
Every autoregressive polynomial $1-\sum_{j=1}^p a_jz^j$ and $1-\sum_{j=1}^p b_{r,j}z^j$ has no zeros on $\{|z|\le1\}$.
\end{assumption}
The stationary causal solutions therefore exist and have geometrically decaying coefficients. Let $\mathcal F_t=\sigma(U_s:s\le t)$. All lag vectors in \eqref{eq:target}--\eqref{eq:source} are $\mathcal F_{t-1}$-measurable, while $U_t$ is independent of $\mathcal F_{t-1}$. Contemporaneous dependence between the target and source innovations is unrestricted apart from \eqref{eq:cov}.

The target is observed at dates $1,\ldots,n$, with its required starting lags. All sources are observed at those dates and on the earlier block $-m+1,\ldots,0$, again with their required starting lags. Unless specified otherwise, $p$ and $q$ are fixed and $m,n\to\infty$. The source process continues through date zero, so its lags at the start of the common period carry information from the earlier period.

The following moments describe the relation between the pasts of the series. The diagonal lag covariances are positive definite. Write
\begin{align}\label{eq:moments}
 \Gp&=\E(Z_tZ_t^\top),&\Gamma_r&=\E(D_{r,t}D_{r,t}^\top),\\[-1pt]
 G_{rs}&=\E(D_{r,t}D_{s,t}^\top),&C_r&=\E(Z_tD_{r,t}^\top).\nonumber
\end{align}
Write
\begin{equation}\label{eq:projection}
 \gamma=\Sg^{-1}\tau,\qquad
 \varepsilon_t=\xi_t-\gamma^\top\eta_t,\qquad
 s=\se=\E\varepsilon_t^2=\sx-\tau^\top\Sg^{-1}\tau.
\end{equation}
Then $\E(\eta_t\varepsilon_t)=0$ and
\begin{equation}\label{eq:representation}
 X_t=a^\top Z_t+\gamma^\top\eta_t+\varepsilon_t.
\end{equation}
This is a linear projection. It gives $\E(\eta_t\varepsilon_t)=0$ even when $\E(\varepsilon_t\mid\eta_t)$ is nonzero. The pair $(\eta_t,\varepsilon_t)$ is independent of the past. The coefficient
\begin{equation}\label{eq:R2}
 R_\eta^2=\frac{\tau^\top\Sg^{-1}\tau}{\sx}\in[0,1)
\end{equation}
is the fraction of contemporaneous target innovation variance explained by a linear combination of source innovations. It measures the potential oracle gain, before accounting for their reconstruction. To see this, imagine regressing $X_t$ on $(Z_t,\eta_t)$ with the true innovations observed. The two regressor blocks are uncorrelated since $\eta_t$ is independent of the past. In the normal equations for $a$, the first-order error is then $\Gp^{-1}n^{-1}\sum_{t=1}^n Z_t\varepsilon_t$. Its covariance at scale $\sqrt n$ is $s\Gp^{-1}$, compared with $\sx\Gp^{-1}$ using the target alone. We call $s\Gp^{-1}$ the oracle covariance. Throughout, $V_1\preceq V_2$ means $c^\top V_1c\le c^\top V_2c$ for every $c$: the comparison applies to each linear combination of the coefficients.

The target slope is identified by its own normal equations since $\Gp\succ0$, including when $\tau=0$. Appendix~\ref{sec:ident} gives a separate identification result using cross-innovation moments alone. A common $p$ keeps the formulas short: for fixed known orders $p_X,p_1,\ldots,p_q$, use the corresponding lag vector in each equation and stack the source coefficients in a vector of length $\sum_r p_r$. The covariance and projection proofs below use no equality of these dimensions.

\section{Two-stage transfer and its estimation cost}\label{sec:split}
To see how fitting a source affects the target, consider one lag and one source. Write $\widehat b$ for an estimate of its slope and $\widehat\eta_t=Y_t-\widehat bY_{t-1}$. In the target equation the substitution is exact:
\[
 X_t=aX_{t-1}+\gamma\widehat\eta_t+\varepsilon_t
              +\gamma(\widehat b-b)Y_{t-1}.
\]
The last term explains why a consistent source estimator can still affect target inference. In the normal equation for $a$ it is multiplied by $X_{t-1}$, and the average of $X_{t-1}Y_{t-1}$ generally has a nonzero limit. If $\widehat b-b$ is of the same order as the target estimation error, this term survives in its limiting distribution. With several lags or sources the same calculation becomes a matrix product.

We first consider a source model fitted before any target data become available. Its coefficients are held fixed during the common period. We call this procedure Split. For each source the preliminary fit and the residual used on a common date are
\begin{equation}\label{eq:bh}
 \widehat b_r=\left(\sum_{t=-m+1}^{0}D_{r,t}D_{r,t}^\top\right)^{-1}
 \sum_{t=-m+1}^{0}D_{r,t}Y_t^{(r)},\qquad
 \widehat\eta_{r,t}=Y_t^{(r)}-\widehat b_r^\top D_{r,t}.
\end{equation}
The target-only least-squares estimator is
\begin{equation}\label{eq:ols}
 \widehat a_{\mathrm{OLS}}=
 \left(\sum_{t=1}^n Z_tZ_t^\top\right)^{-1}\sum_{t=1}^nZ_tX_t.
\end{equation}
Let $\widehat\eta_t=(\widehat\eta_{1,t},\ldots,\widehat\eta_{q,t})^\top$ and $\widehat W_t=(Z_t^\top,\widehat\eta_t^\top)^\top$. The split-sample estimator $\widehat a_{\mathrm{split}}$ is the first $p$ components of
\begin{equation}\label{eq:split}
 \widehat\theta_{\mathrm{split}}=
 \left(\sum_{t=1}^n\widehat W_t\widehat W_t^\top\right)^{-1}
 \sum_{t=1}^n\widehat W_tX_t.
\end{equation}
These inverses exist with probability tending to one. Define the block diagonal matrix $H_t\in\R^{q\times pq}$ with $r$th row block $D_{r,t}^\top$ and put $d_m=((\widehat b_1-b_1)^\top,\ldots,(\widehat b_q-b_q)^\top)^\top$. Then
$\widehat\eta_t=\eta_t-H_td_m$.
Introduce $B\in\R^{pq\times pq}$ and $C_\gamma\in\R^{p\times pq}$ by
\begin{equation}\label{eq:B}
 B_{rs}=(\Sg)_{rs}\Gamma_r^{-1}G_{rs}\Gamma_s^{-1},\qquad
 C_\gamma=(\gamma_1C_1,\ldots,\gamma_qC_q).
\end{equation}
In particular $C_\gamma$ is the $p$ by $pq$ cross-moment of $Z_t$ with the column $H_t^\top\gamma$. $B$ describes the uncertainty in the first-stage coefficients. A first-stage error $d_m$ changes the target residual by $\gamma^\top H_t d_m$; its sample cross-moment with $Z_t$ has leading coefficient $C_\gamma$. Only the part of the reconstruction error that enters this cross-moment affects the target slope to first order.
\begin{theorem}[Transfer with several estimated innovations]\label{thm:split}
Under Assumption~\ref{ass:base}, suppose $n/m\to\kappa\in[0,\infty)$. Then
\begin{align}
 \sqrt m\,d_m&\ \Rightarrow\ N(0,B),\label{eq:sourceCLT}\\
 \sqrt n(\widehat a_{\mathrm{OLS}}-a)&\ \Rightarrow\ N(0,V_{\mathrm{OLS}}),
 &V_{\mathrm{OLS}}&=\sx\Gp^{-1},\label{eq:olsCLT}\\
 \sqrt n(\widehat a_{\mathrm{split}}-a)&\ \Rightarrow\ N(0,V_{\mathrm{split}}),
 &V_{\mathrm{split}}&=s\Gp^{-1}+\kappa\Gp^{-1}C_\gamma BC_\gamma^\top\Gp^{-1}.\label{eq:splitCLT}
\end{align}
The two terms in \eqref{eq:splitCLT} come from asymptotically independent Gaussian components. When $m/n\to\infty$, the additional cost vanishes and the asymptotic variance is the oracle covariance $s\Gp^{-1}$.
\end{theorem}
\begin{proof}
Put $v_t=(D_{1,t}^\top\eta_{1,t},\ldots,D_{q,t}^\top\eta_{q,t})^\top$ and
\[
 \mathcal D_m=\operatorname{diag}\left(m^{-1}\sum_{t=-m+1}^0D_{r,t}D_{r,t}^\top:1\le r\le q\right).
\]
The source normal equations yield the exact identity
\begin{equation}\label{eq:dmnormal}
 \sqrt m\,d_m=\mathcal D_m^{-1}m^{-1/2}\sum_{t=-m+1}^0v_t.
\end{equation}
Because $D_{r,t}$ is measurable with respect to $\mathcal F_{t-1}$ and $\E(\eta_t\mid\mathcal F_{t-1})=0$, the vectors $v_t$ form a stationary martingale difference sequence. Their conditional covariance has $(r,s)$ block $(\Sg)_{rs}D_{r,t}D_{s,t}^\top$. Ergodicity of the causal processes gives
\[
 \mathcal D_m\xrightarrow{P}\operatorname{diag}(\Gamma_1,\ldots,\Gamma_q),\quad
 m^{-1}\sum_{t=-m+1}^0\E(v_tv_t^\top\mid\mathcal F_{t-1})
 \xrightarrow{P}\big[(\Sg)_{rs}G_{rs}\big]_{r,s}.
\]
Choose $0<\nu\le\min\{1,\delta/2\}$. Stability, H\"older's inequality and the $(4+\delta)$th innovation moment give $\E\|v_0\|^{2+\nu}<\infty$. For every $c>0$, conditional Markov's inequality gives
\begin{align*}
 &m^{-1}\sum_{t=-m+1}^0\E\big[\|v_t\|^2\ind_{\{\|v_t\|>c\sqrt m\}}\mid\mathcal F_{t-1}\big]\\[-1pt]
 &\qquad\le c^{-\nu}m^{-\nu/2}
 m^{-1}\sum_{t=-m+1}^0\E(\|v_t\|^{2+\nu}\mid\mathcal F_{t-1})=o_P(1).
\end{align*}
The martingale central limit theorem \citep[Ch.~3]{HallHeyde1980} and \eqref{eq:dmnormal} prove \eqref{eq:sourceCLT}; in particular $d_m=O_P(m^{-1/2})$.

Let $W_t=(Z_t^\top,\eta_t^\top)^\top$, $P_t=(0_p^\top,(H_td_m)^\top)^\top$ and $\theta=(a^\top,\gamma^\top)^\top$. Then $\widehat W_t=W_t-P_t$ and, exactly,
\[
 X_t-\widehat W_t^\top\theta=\varepsilon_t+\gamma^\top H_td_m.
\]
Thus the target normal equations give
\begin{align}\label{eq:splitexpansion}
 \sqrt n(\widehat\theta_{\mathrm{split}}-\theta)
 =\widehat\Omega_n^{-1}\Bigg\{n^{-1/2}\sum_{t=1}^nW_t\varepsilon_t
 -n^{-1/2}\sum_{t=1}^nP_t\varepsilon_t
 +\sqrt n\left(n^{-1}\sum_{t=1}^n\widehat W_t\gamma^\top H_t\right)d_m\Bigg\},
\end{align}
where $\widehat\Omega_n=n^{-1}\sum_{t=1}^n\widehat W_t\widehat W_t^\top$. The ergodic theorem, $d_m=o_P(1)$, and Cauchy--Schwarz show that
\[
 \widehat\Omega_n\xrightarrow{P}\begin{pmatrix}\Gp&0\\0&\Sg\end{pmatrix}=:\Omega.
\]
Since each entry of $H_t\varepsilon_t$ is a martingale difference with finite second moment,
$n^{-1/2}\sum_{t=1}^nP_t\varepsilon_t=O_P(\|d_m\|)=o_P(1)$.
Moreover,
\[
 \E(W_t\gamma^\top H_t)=\binom{C_\gamma}{0_{q\times pq}},\qquad
 n^{-1}\sum_{t=1}^n\widehat W_t\gamma^\top H_t
 =\binom{C_\gamma}{0}+O_P(n^{-1/2}+m^{-1/2}),
\]
using Lemma~\ref{lem:rates} and the bound on $d_m$. Because $\sqrt n\,d_m=O_P(1)$ under $n/m\to\kappa<\infty$, the first $p$ coordinates of \eqref{eq:splitexpansion} satisfy
\begin{equation}\label{eq:linearSplit}
 \sqrt n(\widehat a_{\mathrm{split}}-a)
 =\Gp^{-1}n^{-1/2}\sum_{t=1}^nZ_t\varepsilon_t
 +\Gp^{-1}C_\gamma\sqrt n\,d_m+o_P(1).
\end{equation}
The first martingale sum has limiting covariance $s\Gp$. Joint asymptotic normality of it and the source sum in \eqref{eq:dmnormal} follows by arranging their increments in chronological order: the historical score increments occupy dates $t\le0$, the target increments dates $t\ge1$, and their off-diagonal conditional covariance is zero. Conditional Lindeberg follows from the preceding moment argument. The limiting covariance is block diagonal even though the finite samples are not independent. The two components of \eqref{eq:linearSplit} therefore yield \eqref{eq:splitCLT}. The proof of \eqref{eq:olsCLT} is identical with $\xi_t$ in place of $\varepsilon_t$.
\end{proof}
The second term in \eqref{eq:splitCLT} is nonnegative but need not be small. It depends on the interaction between the source-estimation error and the correlation of the two lag vectors, not merely on the size of the first-stage estimation error.

\begin{corollary}[A one-source no-negative-transfer region]\label{cor:onesource}
Suppose the conditions of Theorem~\ref{thm:split} hold with $q=1$. Write
$\rho^2=\tau^2/(\sx\sigma_\eta^2)\in[0,1)$. Then
\begin{equation}\label{eq:boundSplit}
 (1-\rho^2)V_{\mathrm{OLS}}\preceq V_{\mathrm{split}}
 \preceq(1-\rho^2+\kappa\rho^4)V_{\mathrm{OLS}}.
\end{equation}
In particular $\kappa\rho^2\le1$ suffices for $V_{\mathrm{split}}\preceq V_{\mathrm{OLS}}$. If $\rho^2\in(0,1)$ and $\kappa\le1$, this inequality is strict in every nonzero direction.
\end{corollary}
\begin{proof}
Here $B=\sigma_\eta^2\Gamma_Y^{-1}$, $\gamma=\tau/\sigma_\eta^2$ and $C=\E(Z_tD_t^\top)$. Hence
\[
 V_{\mathrm{split}}=\sx(1-\rho^2)\Gp^{-1}
 +\kappa\frac{\tau^2}{\sigma_\eta^2}\Gp^{-1}C\Gamma_Y^{-1}C^\top\Gp^{-1}.
\]
For $u,v\in\R^p$, the stationary causal representations of $u^\top Z_t$ and $v^\top D_t$ have scalar filter coefficients $(c_j)$ and $(d_j)$, respectively, so that
\[
 u^\top Cv=\tau\sum_{j\ge1}c_jd_j,\quad
 u^\top\Gp u=\sx\sum_{j\ge1}c_j^2,\quad
 v^\top\Gamma_Yv=\sigma_\eta^2\sum_{j\ge1}d_j^2.
\]
Cauchy--Schwarz implies $|u^\top Cv|^2\le\rho^2(u^\top\Gp u)(v^\top\Gamma_Yv)$, whence
$C\Gamma_Y^{-1}C^\top\preceq\rho^2\Gp$. Indeed, take $v=\Gamma_Y^{-1}C^\top u$ in the scalar inequality and divide by $u^\top C\Gamma_Y^{-1}C^\top u$ when it is positive; when it is zero the desired inequality is immediate. Substitution gives \eqref{eq:boundSplit}. If $\kappa\le1$ and $0<\rho^2<1$, then $1-\rho^2+\kappa\rho^4<1$.
\end{proof}
For an AR(1) target and source, write $a,b$ for their coefficients. The lagged variables have filters $1,a,a^2,\ldots$ and $1,b,b^2,\ldots$. Summing geometric series gives $\Gp=\sx/(1-a^2)$, $\Gamma_Y=\sigma_\eta^2/(1-b^2)$ and $C=\tau/(1-ab)$. Substituting into the first display of the proof gives
\begin{equation}\label{eq:ratioSplit}
 \frac{V_{\mathrm{split}}}{V_{\mathrm{OLS}}}
 =1-\rho^2+\kappa\rho^4\frac{(1-a^2)(1-b^2)}{(1-ab)^2}.
\end{equation}
The last fraction belongs to $(0,1]$, since $(1-ab)^2-(1-a^2)(1-b^2)=(a-b)^2$. Similar source and target dynamics therefore produce the \emph{largest} first-stage cost at a fixed innovation correlation and sample-length ratio; similarity is not required to benefit from innovation transfer.

\subsection*{Updating the source fit on the common dates}
Write $N=m+n$ and let $\widehat a_F$ (Full) be the same target regression as in \eqref{eq:split}, with each source fitted by least squares on all $N$ dates. Define $L=\Gp^{-1}C_\gamma$ and $\omega=\lim n/N\in[0,1]$. These limits include a negligible earlier block and an arbitrarily long one.

\begin{theorem}\label{thm:full}
Under Assumption~\ref{ass:base},
\[
 \sqrt n(\widehat a_F-a)\Rightarrow N(0,V_F),\qquad
 V_F=s\Gp^{-1}+\omega LBL^\top .
\]
For one source, $V_F\preceq(1-\rho^2+\omega\rho^4)V_{\rm OLS}$. The bound is strictly below $V_{\rm OLS}$ in every nonzero direction when $\rho\ne0$.
\end{theorem}
\begin{proof}
Let $D_0=\operatorname{diag}(\Gamma_1,\ldots,\Gamma_q)$ and stack the vectors $D_{r,t}\eta_{r,t}$ in a column $v_t$. Denote by $d_F$ the stacked coefficient error from the $N=m+n$ source observations. Replacing the sample lag covariance in each source normal equation by its probability limit gives
\[
 \sqrt N d_F=D_0^{-1}\frac{1}{\sqrt N}\sum_{t=-m+1}^n v_t+o_P(1).
\]
The martingale sum on the right is bounded in probability. Since $n\le N$, it follows that $\sqrt n d_F=O_P(1)$, including when the earlier sample is small. Now use the exact target normal equations \eqref{eq:splitexpansion} with $d_F$ in place of $d_m$. Although $d_F$ uses current-sample data, it is the same coefficient error at every time. It can therefore be factored out of the sum of lagged regressors times $\varepsilon_t$. The bound following \eqref{eq:splitexpansion} still applies. With $L=\Gp^{-1}C_\gamma$ this gives
\[
 \sqrt n(\widehat a_F-a)=
 \Gp^{-1}\frac1{\sqrt n}\sum_{t=1}^n Z_t\varepsilon_t+
 \sqrt{\frac nN}\,L D_0^{-1}\frac1{\sqrt N}\sum_{t=-m+1}^n v_t+o_P(1).
\]

To compare the two terms, order their increments by date. The target increment is zero before date one. On a common date its unscaled conditional cross-moment with source $r$ is
\[
 \E[Z_t\varepsilon_t\eta_{r,t}D_{r,t}^\top\mid\mathcal F_{t-1}]
     =Z_tD_{r,t}^\top\E(\varepsilon_t\eta_{r,t})=0.
\]
Different dates have zero covariance by the martingale difference property. The diagonal conditional variance sums converge by ergodicity to $s\Gp$ and $D_0BD_0$, respectively. For any fixed linear combination of the normalized increments, the sum of their $(2+\nu)$th absolute moments is $O(n^{-\nu/2}+N^{-\nu/2})$ for the $\nu>0$ used in Theorem~\ref{thm:split}. This implies the conditional Lindeberg condition by Markov's inequality. The martingale central limit theorem and the Cram\'er--Wold device give a joint normal limit with the two diagonal covariance blocks above. Multiplying by the two coefficient matrices gives $s\Gp^{-1}+\omega LBL^\top$. For one source Corollary~\ref{cor:onesource}'s filter bound applies with multiplier $\omega$. Its upper bound is strictly below $V_{\rm OLS}$ since $\rho^2(1-\omega\rho^2)>0$ for $0<\rho^2<1$.
\end{proof}
To estimate $V_F$, use the empirical version of $B$ on the full source sample, paired-sample estimates of $L$ and $s$, and the actual fraction $n/N$. The sample moments converge by the same argument as in Proposition~\ref{prop:splitSE}.

\section{Joint estimation and the cost of fitting in stages}\label{sec:joint}
Full uses every source observation, but each source equation is still estimated separately. There are two ways to use the correlations it ignores. One can fit the source equations together and pass their residuals to the target regression. One can also include the target in that fit. We first write the criterion for all equations, then recover the intermediate procedure by retaining only its source contribution in the first stage.

Put $b=(b_1^\top,\ldots,b_q^\top)^\top$ and $Y_t=(Y_t^{(1)},\ldots,Y_t^{(q)})^\top$. For candidate $\beta\in\R^{pq}$, $\alpha\in\R^p$ and $g\in\R^q$ define
\[
 u_t(\beta)=Y_t-H_t\beta,\qquad
 e_t(\alpha,\beta,g)=X_t-\alpha^\top Z_t-g^\top u_t(\beta).
\]
For positive weights $s_0$ and $\Sigma_0$, consider
\begin{equation}\label{eq:criterion}
 Q_{n,m}(\alpha,\beta,g;s_0,\Sigma_0)
 =\frac1{s_0}\sum_{t=1}^{n}e_t(\alpha,\beta,g)^2
 +\sum_{t=-m+1}^{n}u_t(\beta)^\top\Sigma_0^{-1}u_t(\beta).
\end{equation}
Let $\widehat s\to_Ps$ and $\widehat\Sigma\to_P\Sg$ be positive pilot estimators. For instance, use the residual covariance from \eqref{eq:bh} for $\widehat\Sigma$ and the mean squared second-step residual from \eqref{eq:split} for $\widehat s$. Minimize $Q_{n,m}(\alpha,\beta,g;\widehat s,\widehat\Sigma)$ over a fixed compact parameter set whose interior contains $(a,b,\gamma)$, and whose source and target autoregressive coefficients are stable. We denote the first $p$ coordinates of a global minimizer by $\widehat a_{\mathrm{joint}}$. No rate assumption on the pilot weights beyond consistency is required.

Define
\begin{equation}\label{eq:KJ}
 K=\E(H_t^\top\Sg^{-1}H_t),\qquad
 J=\E(H_t^\top\gamma\gamma^\top H_t),\qquad
 C_\gamma=\E\{Z_t(\gamma^\top H_t)\}.
\end{equation}
Here $K,J\in\R^{pq\times pq}$ and $C_\gamma\in\R^{p\times pq}$; the latter agrees with \eqref{eq:B}. The matrix $K$ is positive definite. It measures the information about the source coefficients in their own equations, while $J$ measures the sensitivity of the conditional target equation to those coefficients.

\begin{theorem}[Joint transfer under general innovations]\label{thm:joint}
Suppose Assumption~\ref{ass:base} holds, $m,n\to\infty$ and $m/n\to\lambda\in[0,\infty)$. Assume the positive pilot weights converge in probability to $s$ and $\Sg$, respectively, and that the compact parameter set described above contains the true parameter in its interior. Put
\begin{equation}\label{eq:AM}
 M_\lambda=J+s(1+\lambda)K,\qquad
 A_\lambda=\Gp-C_\gamma M_\lambda^{-1}C_\gamma^\top.
\end{equation}
Then $M_\lambda$ and $A_\lambda$ are positive definite. The joint estimator is consistent and
\begin{equation}\label{eq:jointCLT}
 \sqrt n(\widehat a_{\mathrm{joint}}-a)\ \Rightarrow\
 N(0,V_{\mathrm{joint}}),\qquad V_{\mathrm{joint}}=sA_\lambda^{-1}.
\end{equation}
The result does not require Gaussian innovations. Moreover, for any fixed number of sources,
\begin{equation}\label{eq:jointdominance}
 s\Gp^{-1}\preceq V_{\mathrm{joint}}\preceq\sx\Gp^{-1}=V_{\mathrm{OLS}}.
\end{equation}
If the innovation vectors are jointly Gaussian, $V_{\mathrm{joint}}$ is additionally the inverse efficient information for $a$ in the finite-dimensional Gaussian experiment with unknown $(b,\gamma,s,\Sg)$.
\end{theorem}
The matrix $A_\lambda/s$ measures how much information about $a$ remains when $b$ must also be estimated. If $b$ were known, the information would be $\Gp/s$. Appendix~\ref{app:joint} derives the correction by eliminating the source coefficients from the joint normal equations. We next give a linear implementation and compare it with procedures that use the same dates.

\subsection*{A linear fit and a covariance ordering}
Let $\widetilde g$ be the loading from Full, let $\widetilde s$ be its target residual mean square, and let $\widetilde\Sigma$ be the mean outer product of the full-history source residuals. These pilots are consistent even when $m/n\to0$. Fix them in \eqref{eq:criterion} and minimize over $(\alpha,\beta)$ by weighted linear least squares. Denote the target coefficient by $\widehat a_G$ (GLS). On the paired dates the residual vector is $(r_t,u_t^\top)^\top$, where $r_t=X_t-\alpha^\top Z_t$. For covariance parameters $(g,s_0,\Sigma_0)$ its quadratic form satisfies
\[
 \binom{r_t}{u_t}^{\!\top}
 \begin{pmatrix}s_0+g^\top\Sigma_0g&g^\top\Sigma_0\\ \Sigma_0g&\Sigma_0\end{pmatrix}^{-1}
 \binom{r_t}{u_t}
 =(r_t-g^\top u_t)^2/s_0+u_t^\top\Sigma_0^{-1}u_t .
\]
On the earlier dates only the last term is observed. This is the unequal-history SUR criterion. Computationally, the transformed target response is $X_t-\widetilde g^\top Y_t$ with design $(Z_t^\top,-\widetilde g^\top H_t)$; the source equations have response $Y_t$ and design $(0,H_t)$. Whitening and stacking these rows gives a single linear system. We use the unrestricted solution. Stability of the true interior parameter and consistency place it in the stable region with probability tending to one.

An intermediate procedure uses GLS only among the sources. Its source coefficient minimizes
\[
 \sum_{t=-m+1}^n u_t(\beta)^\top\widetilde\Sigma^{-1}u_t(\beta).
\]
Reconstruct the residuals on the common dates and regress the target on its own lags and these residuals. Write $\widehat a_S$ (System) for the resulting target slope. With one source System equals Full exactly.

\begin{theorem}\label{thm:order}
Under Assumption~\ref{ass:base}, for $m/n\to\lambda<\infty$,
\[\sqrt n(\widehat a_G-\widehat a_{\rm joint})=o_P(1).\]
System is asymptotically normal at rate $\sqrt n$ with covariance
$V_S=s\Gp^{-1}+\omega LK^{-1}L^\top$, where $\omega=(1+\lambda)^{-1}$. In particular,
\[
 s\Gp^{-1}\preceq V_{\rm joint}\preceq V_S\preceq V_F,\qquad
 V_S\preceq(1-R_\eta^2+\omega R_\eta^4)V_{\rm OLS}.
\]
Here $R_\eta^4=(R_\eta^2)^2$. When $\lambda>0$, $V_F\preceq V_{\rm split}$. With an informative source vector ($R_\eta^2>0$), System and GLS strictly improve on OLS in every direction.
\end{theorem}
\begin{proof}
We first identify the estimating error of each linear fit, then compare their covariance matrices.

\emph{The fixed-pilot fit.} Let $D_t(g)=(Z_t^\top,-g^\top H_t)^\top$ denote the column obtained by transposing the transformed target design row. At $(a,b)$ its response minus fitted value equals $\varepsilon_t-(g-\gamma)^\top\eta_t$. For positive weights $(s_0,\Sigma_0)$ the normalized score for $(a,b)$ is therefore
\[
 \frac1{s_0\sqrt n}\sum_{t=1}^n D_t(g)
        \{\varepsilon_t-(g-\gamma)^\top\eta_t\}
 +\binom{0}{n^{-1/2}\sum_{t=-m+1}^n H_t^\top\Sigma_0^{-1}\eta_t}.
\]
Every entry in $D_t(g)$ is a linear combination of past observations, with coefficients constant across dates. Expand the first sum at $(\gamma,s)$: each difference term is a pilot error, or a product of pilot errors, times a normalized sum of a lag times a current innovation. Each such sum is $O_P(1)$ since its martingale increments have bounded second moment. In the second sum the entries of $\widetilde\Sigma^{-1}-\Sg^{-1}$ likewise factor out; $N/n$ is bounded here. Consequently the pilot score differs from the true-weight score by $o_P(1)$ even though the pilots use the same observations. In fact, multiplying the transformed design rows gives the limiting Gram matrix explicitly:
\[
 I_{ab}=
 \begin{pmatrix}
 \Gp/s & -C_\gamma/s\\
 -C_\gamma^\top/s & J/s+(1+\lambda)K
 \end{pmatrix}.
\]
The target contributes all four blocks, and the $N$ source dates add $(1+\lambda)K$ to the lower-right block in the limit. For any $(u,v)$ its quadratic form is $s^{-1}\E(u^\top Z_t-\gamma^\top H_t v)^2+(1+\lambda)v^\top K v$, strictly positive unless $u=v=0$. The linear normal equations now give the same leading term $I_{ab}^{-1}(S_{a,n}^\top,S_{b,n}^\top)^\top$ as the joint expansion \eqref{eq:jointlin}.

\emph{The source fit.} Write $w_t=H_t^\top\Sg^{-1}\eta_t$ and let $d_S$ be the coefficient error in System's source regression. Its normal equations give
\[
 \sqrt N d_S=
 \left(\frac1N\sum H_t^\top\widetilde\Sigma^{-1}H_t\right)^{-1}
 \frac1{\sqrt N}\sum H_t^\top\widetilde\Sigma^{-1}\eta_t
 =K^{-1}\frac1{\sqrt N}\sum w_t+o_P(1),
\]
where both sums extend over the full history. Indeed the first average converges to $K$, and the pilot terms in the second sum are negligible by the preceding argument with normalization $\sqrt N$. Here $\E(w_tw_t^\top)=K$ and $\E(Z_t\varepsilon_tw_t^\top\mid\mathcal F_{t-1})=0$. Substitution in the target expansion of Theorem~\ref{thm:full} gives $V_S$.

To compare System with Full, use $D_0$ and $v_t$ from that theorem. Conditional on the past,
$\E[\eta_{r,t}(\Sg^{-1}\eta_t)_j\mid\mathcal F_{t-1}]=\mathbf 1_{\{r=j\}}$.
Thus the $(r,j)$ block of $\E(v_tw_t^\top)$ is zero for $r\ne j$ and is $\Gamma_r$ for $r=j$. Expanding the variance of the difference gives
\[
 \Var(D_0^{-1}v_t-K^{-1}w_t)
   = B+K^{-1}-2K^{-1}=B-K^{-1}\succeq0 .
\]
Premultiplication by $L$ and postmultiplication by $L^\top$ preserve this ordering. This proves $V_S\preceq V_F$.

\emph{What the target adds.} Let $h_t=H_t^\top\gamma$. Its best linear predictor from $Z_t$ is $C_\gamma^\top\Gp^{-1}Z_t$. Its residual covariance is therefore
$T=J-C_\gamma^\top\Gp^{-1}C_\gamma\succeq0$.
Eliminating the target block $\Gp/s$ from $I_{ab}$ leaves the source block
\[
 J/s+(1+\lambda)K-(-C_\gamma^\top/s)(s\Gp^{-1})(-C_\gamma/s)
   =(1+\lambda)K+T/s .
\]
The upper-left block of $I_{ab}^{-1}$ is consequently
\[
 V_{\rm joint}=s\Gp^{-1}+L\{(1+\lambda)K+T/s\}^{-1}L^\top .
\]
For positive definite matrices inversion reverses the variance ordering. Adding $T/s$ reduces the inverse, and removing it gives exactly $V_S$. The added term in the display is itself positive semidefinite, giving the oracle lower bound.

\emph{Comparison with target-only estimation.} Put $u=\gamma^\top\Sg\gamma=\sx R_\eta^2$. For any vector $x$, Cauchy--Schwarz applied to $\Sg^{1/2}\gamma$ and $\Sg^{-1/2}x$ gives $(\gamma^\top x)^2\le u x^\top\Sg^{-1}x$. Taking $x=H_tv$ and averaging proves $J\preceq uK$. Now retain in each target lag only the part driven by the projected shocks $\gamma^\top\eta_t$. Call the resulting lag vector $Z_t^{(\eta)}$. Filtering the orthogonal shock remainder separately gives
$\Var(Z_t^{(\eta)})=R_\eta^2\Gp$ and $\Cov(Z_t^{(\eta)},h_t)=C_\gamma$; the filter calculation is written out in \eqref{eq:partiallag}. For $u>0$, for any $x$ and $v$,
\[
 0\le\Var(x^\top Z_t^{(\eta)}-v^\top h_t)
 \le R_\eta^2 x^\top\Gp x-2x^\top C_\gamma v+u v^\top K v .
\]
The quadratic on the right is smallest at $v=u^{-1}K^{-1}C_\gamma^\top x$. At this value its nonnegativity gives $C_\gamma K^{-1}C_\gamma^\top\preceq uR_\eta^2\Gp$. If $u=0$, $\gamma=0$ and the inequality also holds. Substituting this bound in $V_S$, and using $s=\sx(1-R_\eta^2)$, proves the stated upper bound. The strict gain follows from $R_\eta^2(1-\omega R_\eta^2)>0$ for $0<R_\eta^2<1$. Finally $V_F\preceq V_{\rm split}$ follows since $1/(1+\lambda)<1/\lambda$ for $\lambda>0$ and $LBL^\top\succeq0$.
\end{proof}

The matrix $T$ has a direct interpretation. Varying a source coefficient changes the fitted target equation through the weighted source lags. The component predicted by the target lags can be absorbed by changing the target coefficients. The remaining variation identifies the source coefficients within the target equation itself. If $T=0$ the target adds no such information and GLS has the same limiting covariance as System. If $L^\top c=0$, the two procedures likewise agree to first order in variance for the contrast $c^\top a$, even when $T\ne0$. For Full, the use of equationwise fits introduces a further cost $\omega L(B-K^{-1})L^\top$. This term can be large enough to reverse the oracle gain.

\paragraph{The size of the gain with one source.}
For $q=1$, set $v=\sigma_\eta^2$, $C=\E(Z_tD_t^\top)$ and
\[
 d_\lambda=\frac{\gamma^2}{\gamma^2+(1+\lambda)s/v}
 =\frac{\rho^2}{\rho^2+(1+\lambda)(1-\rho^2)}.
\]
The joint covariance reduces to
\begin{equation}\label{eq:jointone}
 V_{\mathrm{joint}}=s\left(\Gp-d_\lambda C\Gamma_Y^{-1}C^\top\right)^{-1}.
\end{equation}
For an AR(1) target and source, with $f(a,b)=(1-a^2)(1-b^2)/(1-ab)^2$, we obtain the exact limiting variance ratios
\begin{equation}\label{eq:bothratios}
 \frac{V_{\mathrm{split}}}{V_{\mathrm{OLS}}}=1-\rho^2+\kappa\rho^4f(a,b),\qquad
 \frac{V_{\mathrm{joint}}}{V_{\mathrm{OLS}}}=\frac{1-\rho^2}{1-d_\lambda\rho^2f(a,b)}.
\end{equation}
For Full, the first ratio in \eqref{eq:bothratios} has $\omega$ in place of $\kappa$; that for System is identical. Thus these formulas compare all the feasible fits at given values of the persistence, innovation correlation and history lengths. The Split formula requires $\lambda>0$ when $\kappa=1/\lambda$.

\paragraph{A two-source example.}
Take AR(1) coefficients $(a,b_1,b_2)=(0.6,0.6,-0.6)$, unit innovation variances, $\tau=(0.65,0.55)^\top$, $(\Sg)_{12}=0.98$ and $m/n\to1$. The covariance is positive definite: $s=0.38636\ldots>0$. Here $\gamma=(2.80303\ldots,-2.19697\ldots)^\top$; the target adjustment uses the difference between two strongly correlated shocks. Writing $C_r=\tau_r/(1-ab_r)$ and $G_{rs}=(\Sg)_{rs}/(1-b_rb_s)$ gives, by \eqref{eq:B},
\[
 V_F/V_{\rm OLS}=0.38636\ldots+\tfrac12(2.70644\ldots)=1.73959\ldots .
\]
Thus the one-source guarantee for equationwise Full cannot extend to two sources under the assumptions of the paper.

\begin{proposition}\label{prop:unbounded}
For every finite $\lambda\ge0$, the ratio $V_F/V_{\rm OLS}$ is unbounded over Gaussian models with two AR(1) sources and fixed distinct stable source coefficients. The target coefficient can also be held fixed.
\end{proposition}
\begin{proof}
Normalize all innovation variances to one. Fix $r,d>0$ with $r^2+2d^2<1$, put $(\Sg)_{12}=1-h$, and take $\tau=(r+d\sqrt h,r-d\sqrt h)^\top$ for $0<h<1$. In the sum and difference directions the source covariance has eigenvalues $2-h$ and $h$. Thus
\[
 R_\eta^2=2r^2/(2-h)+2d^2,\qquad
 \gamma_{1,2}=r/(2-h)\ \mathbin{\pm}\ d/\sqrt h .
\]
For small $h$ the full innovation covariance is positive definite and the oracle fraction $1-R_\eta^2$ stays bounded away from zero. By \eqref{eq:B}, $B_{ii}=1-b_i^2$ and
\[
 B_{12}=(1-h)^2(1-b_1^2)(1-b_2^2)/(1-b_1b_2).
\]
The determinant of its limit is
\[
 (1-b_1^2)(1-b_2^2)
 \left[1-\frac{(1-b_1^2)(1-b_2^2)}{(1-b_1b_2)^2}\right].
\]
Both diagonal entries are positive and the bracket is strictly positive because $(1-b_1b_2)^2-(1-b_1^2)(1-b_2^2)=(b_1-b_2)^2>0$. Both $C_i=\tau_i/(1-ab_i)$ have nonzero limits. Thus $\sqrt h\,C_\gamma$ tends to the nonzero row $d\,r((1-ab_1)^{-1},-(1-ab_2)^{-1})$. The smallest eigenvalue of $B$ stays above a positive constant, so $C_\gamma B C_\gamma^\top$ grows at least as fast as a positive constant times $h^{-1}$. The target lag variance $\Gp=1/(1-a^2)$ is fixed. Theorem~\ref{thm:full} implies $V_F/V_{\rm OLS}\to\infty$ as $h\downarrow0$, since $\omega>0$. This compares pointwise asymptotic variances across nonsingular models; no triangular-array limit in $h$ is used.
\end{proof}

Proposition~\ref{prop:unbounded} approaches a singular source innovation correlation matrix while the autoregressive coefficients stay fixed. The following bound shows why this matters. Let $P$ be the correlation matrix of $\eta_t$ and write $\chi(P)=\lambda_{\max}(P)/\lambda_{\min}(P)$.

\begin{corollary}\label{cor:conditioning}
Under the assumptions of Theorem~\ref{thm:order}, the covariance of Full satisfies
\[
 V_F\preceq \bigl[1-R_\eta^2+\omega\,\chi(P)(R_\eta^2)^2\bigr]V_{\rm OLS}.
\]
Hence Full strictly improves on target-only OLS in every direction if $R_\eta^2>0$ and $\omega\,\chi(P)R_\eta^2<1$.
\end{corollary}
\begin{proof}
Divide each source series by the standard deviation of its innovation. This preserves its autoregressive coefficients and rescales its fitted residuals by the same factor. The column space of the target regression, its target slope and $R_\eta^2$ are unchanged. In these units $\Sg=P$. Put $D_0=\E(H_t^\top H_t)=\operatorname{diag}(\Gamma_1,\ldots,\Gamma_q)$. The influence term of the separate source fits is $D_0^{-1}H_t^\top\eta_t$. Independence of the innovation vector from the past gives
\[
 B=D_0^{-1}\E(H_t^\top P H_t)D_0^{-1}
 \preceq \lambda_{\max}(P)D_0^{-1}.
\]
For the joint source fit, $K=\E(H_t^\top P^{-1}H_t)\preceq D_0/\lambda_{\min}(P)$. Inverting gives $D_0^{-1}\preceq K^{-1}/\lambda_{\min}(P)$, so $B\preceq\chi(P)K^{-1}$. Recall from Theorems~\ref{thm:full} and~\ref{thm:order} that
\[
 V_F=s\Gp^{-1}+\omega LBL^\top,\qquad
 LK^{-1}L^\top\preceq (R_\eta^2)^2 V_{\rm OLS}.
\]
Since $s\Gp^{-1}=(1-R_\eta^2)V_{\rm OLS}$, substitution proves the bound. Its multiplier is strictly below one under the stated condition.
\end{proof}
With one source $\chi(P)=1$, recovering the bound in Theorem~\ref{thm:full}. More generally, a uniform upper bound on $\chi(P)$ bounds the variance ratio for every target contrast. A large condition number alone does not imply a loss: the construction in Proposition~\ref{prop:unbounded} also uses distinct source dynamics. For a fixed informative model, a longer earlier history reduces $\omega$ and can suffice for separate fits to improve on OLS.

\begin{corollary}\label{cor:long}
If $m/n\to\infty$, Full, System, GLS, Split and the joint minimizer all have limiting covariance $s\Gp^{-1}$ at rate $\sqrt n$ and the same first-order target expansion.
\end{corollary}
\begin{proof}
Write $N=m+n$. For a two-stage fit the leading reconstruction term in \eqref{eq:linearSplit} is $\sqrt n$ times the source coefficient error. The latter is $O_P(m^{-1/2})$ for Split and $O_P(N^{-1/2})$ for Full and System. Both contributions vanish when $m/n\to\infty$.

For the joint minimizer there are two different rates. First divide the entire criterion by $N$. Uniformly on the parameter compact, its target part is $O_P(n/N)=o_P(1)$, since the average target squared residual has an integrable polynomial envelope. The source part converges uniformly to the quadratic in \eqref{eq:sourcepop}. Its unique minimum in $\beta$ gives $\widehat b\to_P b$. Next hold $\widehat b$ fixed and divide the target contribution by $n$. The source term then cancels in comparisons of $(\alpha,g)$. The target objective converges uniformly to its value at $b$, whose excess over the minimum is
\[
 s^{-1}\big\{(\alpha-a)^\top\Gp(\alpha-a)+(g-\gamma)^\top\Sg(g-\gamma)\big\}.
\]
The comparison point $(a,\widehat b,\gamma)$ is feasible with probability tending to one because the truth is interior. This proves consistency of the remaining coordinates.

For the expansion, order the parameters as $(a,g,b)$ and set
$D=\operatorname{diag}(\sqrt n I_p,\sqrt n I_q,\sqrt N I_{pq})$.
The normalized score $D^{-1}\partial(-Q_{n,m}/2)$ at the truth is $O_P(1)$ by the martingale variance bounds. In the similarly normalized negative Hessian, the source contribution to the $b$ block tends to $K$ and the target contribution is $O_P(n/N)$. Each block linking $b$ to $(a,g)$ has only $n$ terms and is divided by $\sqrt{nN}$, hence is $O_P(\sqrt{n/N})$. The $a,g$ cross-block tends to zero since current innovations are orthogonal to past lags. The other diagonal blocks tend to $\Gp/s$ and $\Sg/s$. These limits also hold along the segment between the true and estimated parameters by consistency and the polynomial moment bound in Appendix~\ref{app:joint}. Applying the integral score expansion with this normalization, the first row gives
\[
 \sqrt n(\widehat a_{\rm joint}-a)
   = \Gp^{-1}n^{-1/2}\sum_{t=1}^n Z_t\varepsilon_t+o_P(1).
\]
For the linear GLS fit the $g$ row and column are absent. Its normalized score changes by $o_P(1)$ on inserting the pilots, as in Theorem~\ref{thm:order}, now with $\sqrt N$ in the source row. The same first row and limiting covariance follow.
\end{proof}

\begin{remark}[Gaussian efficiency]\label{rem:gaussian}
Under Gaussian innovations the observed transition densities give a parametric likelihood. For other innovation laws the same quadratic criterion is a pseudo-likelihood \citep{GMT1984}. Its score for the slopes is linear in the current shocks with coefficients determined by past observations. This gives the same slope covariance under the stated moment assumptions. An estimator using additional features of a known non-Gaussian density could have a different efficiency bound.
\end{remark}

\begin{remark}[Unknown intercepts]\label{rem:intercept}
The centered formulation also covers autoregressions with unknown constant means for the purpose of first-order inference on slope coefficients. Write the models as $(X_t-\mu_X)=a^\top(Z_t-\mu_X\mathbf1_p)+\xi_t$ and $(Y_t^{(r)}-\mu_r)=b_r^\top(D_{r,t}-\mu_r\mathbf1_p)+\eta_{r,t}$. Fitting unrestricted intercepts amounts to centering each fitted regression. At the true parameter, the cross-information between its slope score and its intercept score is zero because the centered lag vectors have mean zero. The same is true of the cross-covariance of their martingale scores. Thus the Schur complements defining the slope covariances are unchanged. The argument presumes stationary means and correctly specified fixed-order autoregressions; it does not justify arbitrary trending or misspecified regressions.
\end{remark}

\section{Standard errors}\label{sec:inference}
All covariance formulas above describe the distribution of $\sqrt n(\widehat a-a)$. Thus an estimated matrix $\widehat V$ gives standard error $\sqrt{c^\top\widehat V c/n}$ for $c^\top\widehat a$. For example, taking $c$ to be the $j$th unit vector gives $\sqrt{\widehat V_{jj}/n}$ for a single lag coefficient. We now specify the moments needed to compute $\widehat V$. Let $\widehat\Gamma_X=n^{-1}\sum_{t=1}^nZ_tZ_t^\top$. Use the pretarget source block to estimate $\Gamma_r$, $G_{rs}$ and $\Sg$ by their sample counterparts and fitted source residuals. Denote the corresponding estimate of $B$ by $\widehat B$. Let $\widehat\gamma$ be the estimated loading vector from \eqref{eq:split}, and put
\[
 \widehat C_r=n^{-1}\sum_{t=1}^nZ_tD_{r,t}^\top,
 \qquad\widehat C_\gamma=(\widehat\gamma_1\widehat C_1,\ldots,
 \widehat\gamma_q\widehat C_q).
\]
With $\widehat s$ the mean squared second-step residual, define
\begin{equation}\label{eq:vhatSplit}
 \widehat V_{\mathrm{split}}=\widehat s\,\widehat\Gamma_X^{-1}
 +\frac{n}{m}\widehat\Gamma_X^{-1}\widehat C_\gamma\widehat B
 \widehat C_\gamma^\top\widehat\Gamma_X^{-1}.
\end{equation}
Similarly, $\widehat V_{\mathrm{OLS}}=\widehat\sigma_X^2\widehat\Gamma_X^{-1}$, with $\widehat\sigma_X^2$ the target-only residual variance.
\begin{proposition}[Two-stage standard errors]\label{prop:splitSE}
Under Theorem~\ref{thm:split}, $\widehat V_{\mathrm{split}}\to_PV_{\mathrm{split}}$ and $\widehat V_{\mathrm{OLS}}\to_PV_{\mathrm{OLS}}$. For every nonzero $v\in\R^p$,
\[
 \frac{\sqrt n\,v^\top(\widehat a_{\mathrm{split}}-a)}
 {\sqrt{v^\top\widehat V_{\mathrm{split}}v}}\Rightarrow N(0,1).
\]
\end{proposition}
\begin{proof}
The source OLS estimator is consistent. Replacing source innovations by their fitted residuals changes each sample second moment by $o_P(1)$, by Cauchy--Schwarz, consistency and bounded sample lag moments. The ergodic theorem therefore gives the consistency of all the empirical matrices in \eqref{eq:vhatSplit}. Their limiting inverses are well defined, and the result follows from continuous mapping, Theorem~\ref{thm:split} and Slutsky's lemma.
\end{proof}
For the joint fit, the empirical cross-moment has $(r)$th block $\widehat\gamma_{{\rm joint},r}\widehat C_r$. In matrix form, use the fitted $\widehat\gamma_{\mathrm{joint}}$ and the weights $\widehat s,\widehat\Sigma$ to define
\begin{align*}
 \widehat K&=\frac1{m+n}\sum_{t=-m+1}^{n}H_t^\top\widehat\Sigma^{-1}H_t,&
 \widehat J&=\frac1n\sum_{t=1}^{n}H_t^\top\widehat\gamma_{\mathrm{joint}}\widehat\gamma_{\mathrm{joint}}^\top H_t,\\
 \widehat C_{\gamma,\mathrm{joint}}&=\frac1n\sum_{t=1}^{n}Z_t\widehat\gamma_{\mathrm{joint}}^\top H_t.
\end{align*}
Then
\begin{equation}\label{eq:vhatJoint}
 \widehat V_{\mathrm{joint}}
 =\widehat s\left\{\widehat\Gamma_X-
 \widehat C_{\gamma,\mathrm{joint}}
 [\widehat J+\widehat s(1+m/n)\widehat K]^{-1}
 \widehat C_{\gamma,\mathrm{joint}}^\top\right\}^{-1}.
\end{equation}
\begin{proposition}[Joint standard errors beyond Gaussianity]\label{prop:jointSE}
Under the assumptions of Theorem~\ref{thm:joint}, including for non-Gaussian innovation vectors, $\widehat V_{\mathrm{joint}}\to_PV_{\mathrm{joint}}$ and for every fixed nonzero $v\in\R^p$,
\[
 \frac{\sqrt n\,v^\top(\widehat a_{\mathrm{joint}}-a)}
 {\sqrt{v^\top\widehat V_{\mathrm{joint}}v}}\Rightarrow N(0,1).
\]
\end{proposition}
\begin{proof}
Stationary laws of large numbers and consistency of the fitted coefficient and weight estimators give $\widehat K\to_PK$, $\widehat J\to_PJ$, $\widehat C_{\gamma,\mathrm{joint}}\to_PC_\gamma$ and $\widehat\Gamma_X\to_P\Gp$. Both matrices inverted in \eqref{eq:vhatJoint} converge to positive definite limits by Theorem~\ref{thm:joint}. The assertion follows by continuous mapping and Slutsky's lemma.
\end{proof}

For System substitute $\widehat K^{-1}$ for $\widehat B$ in the Full covariance estimate. For the linear GLS fit use the fixed loading pilot in \eqref{eq:vhatJoint}. All substitutions are continuous at the population moments, so the same Studentization applies. In particular, the natural joint confidence ellipsoid uses the $\chi^2_p$ quantile for the squared standardized error. When a source model is frozen before the target sample and cannot be refitted, Appendix~\ref{app:moments} gives a pointwise choice between Split and OLS.
\section{Finite-sample comparisons}\label{sec:numerical}
The first comparison holds the simulated path fixed and changes only how the source equations are fitted. Each design in Table~\ref{tab:comparison} uses 2,000 independent replications, a burn-in of 500 dates and all required starting lags. We use OLS as a benchmark. Comparing Split with Full isolates the additional dates. Comparing Full with System holds the dates fixed and changes how the source equations are weighted. Comparing System with GLS then isolates the contribution of the target equation to the fit. GLS is the fixed-pilot linear fit of Theorem~\ref{thm:order}, with pilots from Full. All fits use unrestricted slopes. Every estimate is computed by linear least squares, and every replication enters the tables.

\begin{table}[htbp]\centering\small
\caption{Coefficient RMSE relative to OLS. The OLS column gives its absolute RMSE.}\label{tab:comparison}
\begin{tabular}{lrrrrrrr}\toprule
Design&$n$&$m$&OLS&Split&Full&System&GLS\\\midrule
Stress&200&50&0.057&1.363&0.795&0.795&0.745\\
Short persistent&30&30&0.116&0.814&0.686&0.686&0.687\\
Uncorrelated&50&50&0.114&1.015&1.015&1.015&1.015\\
Long history&100&400&0.082&0.623&0.614&0.614&0.608\\
Asymmetric AR(2)&150&150&0.113&0.818&0.775&0.770&0.763\\
Correlated sources&200&200&0.057&1.529&1.237&0.688&0.675\\
\bottomrule\end{tabular}
\end{table}

In the four one-source Gaussian designs, the respective triples $(a,b,\rho)$ are $(.60,.45,.80)$, $(.90,.80,.80)$, $(.60,-.25,0)$ and $(.60,-.25,.80)$ in table order. Innovation variances are one. RMSE is the square root of the average squared Euclidean coefficient error. System and Full coincide with one source. In the short-history stress design, the population formulas give limiting RMSE ratios $1.389$, $0.821$ and $0.750$ for Split, Full and GLS. The main improvement in Table~\ref{tab:comparison} comes from updating the source model with the common dates. GLS gives a further improvement on the same data. For Split, Full and GLS, respectively, the absolute biases are $0.0126$, $0.0052$ and $0.0057$, and the empirical standard deviations (divisor 2,000) are $0.0773$, $0.0454$ and $0.0425$. Sampling variability accounts for most of the RMSE difference.

\begin{figure}[htbp]\centering\includegraphics[width=.89\linewidth]{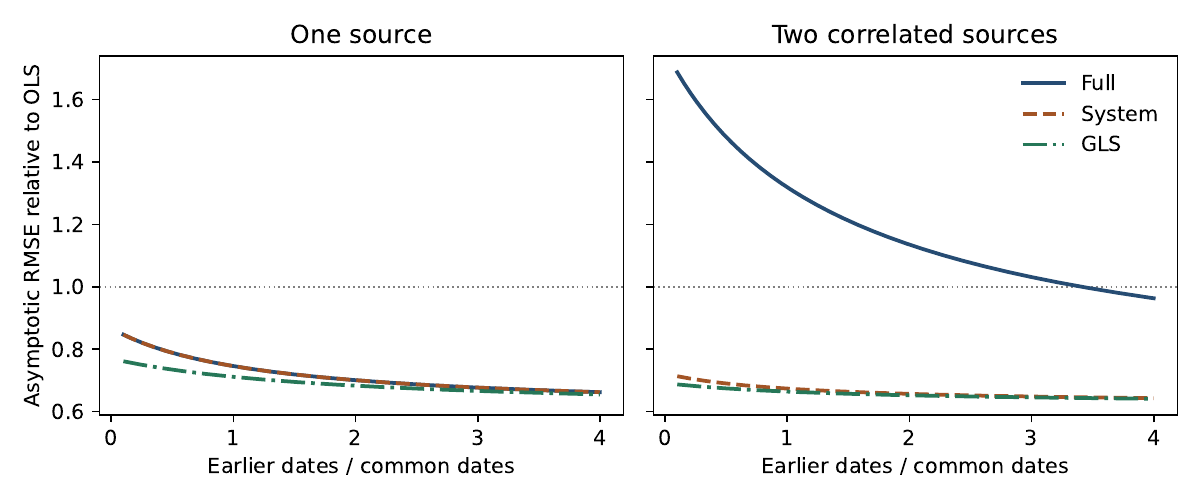}
\caption{Population RMSE ratios for the stress design (left) and the two-source counterexample (right). The dotted line is target-only OLS. Full and System coincide in the left panel.}\label{fig:precision}
\end{figure}

We quantify Monte Carlo uncertainty using the replication-wise difference in squared errors, first method minus second. In the stress design, Split minus Full is $0.00405$ (Monte Carlo standard error $0.00020$); Full minus GLS is $0.000252$ ($0.000038$). In the short persistent design Full minus GLS is $-0.000019$ ($0.000088$). There the two point estimates have nearly identical RMSE. At zero correlation the population variances agree and fitting an unnecessary control entails a small finite-sample cost. The final Gaussian design in Table~\ref{tab:comparison} is the two-source counterexample following Theorem~\ref{thm:order}. Full loses precision, whereas System gains substantially. In that design the paired mean squared-error difference between Full and System is $0.00338$ ($0.00014$), compared with $0.000055$ ($0.000011$) between System and GLS. Figure~\ref{fig:precision} shows how this distinction changes with the length of the earlier record.

\paragraph{Inference with asymmetric innovations.}
The remaining design has a target AR(2) with coefficients $(.55,-.15)$ and two sources with coefficients $(.20,.20)$ and $(-.35,.10)$. The innovation vector is $U_t=L_0z_t$, where $L_0$ is the lower Cholesky factor of the correlation matrix with target--source entries $.65,.40$ and source--source entry $.26$. The coordinates of $z_t$ are independent unit exponentials minus one. For example, if $c=(1,-\gamma^\top)L_0$, then $\E(\varepsilon_t^2\eta_{r,t})=2\sum_j c_j^2(L_0)_{r+1,j}$ because each standardized exponential has third central moment two. For the first source this is strictly positive. Thus the cancellation in Appendix~\ref{app:joint} is tested with a genuinely nonzero conditional cross-block. The empirical covariance of $\sqrt n(\widehat a_G-a)$ and its theoretical counterpart are
\[
 \begin{pmatrix}.546&-.273\\-.273&.570\end{pmatrix},
 \qquad
 \begin{pmatrix}.564&-.265\\-.265&.557\end{pmatrix}.
\]
The theoretical matrix uses the stationary companion-state covariance obtained from its discrete Lyapunov equation. The two marginal 95\% Wald intervals cover in 95.6\% and 94.9\% of replications; the joint 95\% ellipse covers in 94.75\% (Monte Carlo standard error $0.50$ percentage points). The ellipse uses the target block of the inverse empirical weighted Gram matrix; algebraically this is \eqref{eq:vhatJoint} divided by $n$ with the fixed pilots. For the persistent scalar design with $n=30$, the empirical scaled variance is $.167$ against a theoretical $.093$, and coverage is $93.25\%$. The approximation is appreciably less accurate there.

The reconstruction correction matters most for a short preliminary fit. In a separate experiment with $(a,b,\rho)=(.55,.45,.8)$, $n=180$, $m=60$ and 2,000 replications, Split intervals based on the oracle term alone cover in $68.1\%$ of Gaussian samples. Using the full Split variance gives $93.75\%$. For standardized bivariate Student innovations with seven degrees of freedom and a common random scale, the corresponding rates are $66.2\%$ and $95.15\%$.

\section{What the innovation restriction implies for quarterly GDP}
We use quarterly US real GDP, consumption and private investment from 1959Q1 to 2009Q3 \citep{statsmodels2024}, taking $100$ times the first log difference of each series. We first examine the parameter that motivates the method, the AR(1) coefficient of GDP growth. We use the last estimation window of the 40-quarter rolling exercise, from 1999Q3 to 2009Q2 inclusive. This gives 40 target responses and 200 auxiliary responses through the same endpoint. Each equation has its own intercept.

\begin{table}[htbp]\centering\small
\caption{Persistence of GDP growth on the final 40-quarter estimation window. Standard errors are model-based.}\label{tab:persistence}
\begin{tabular}{lrrrrr}\toprule
&\multicolumn{2}{c}{Target OLS}&\multicolumn{2}{c}{Joint GLS}&\\
\cmidrule(lr){2-3}\cmidrule(lr){4-5}
Auxiliary series & Slope & Std.\ error & Slope & Std.\ error & $\widehat\rho$\\\midrule
Consumption & .442 & .143 & .293 & .130 & .425\\
Investment  & .442 & .143 & .012 & .100 & .681\\
\bottomrule\end{tabular}
\end{table}

In Table~\ref{tab:persistence}, $\widehat\rho$ is the sample correlation on the common dates between target-only OLS residuals and full-history auxiliary residuals. The OLS standard error uses the target residual mean square. For GLS we take the square root of the slope entry on the diagonal of the inverse weighted Gram matrix, including both intercepts in the fit. Investment has the stronger residual correlation and yields the larger reduction in the estimated standard error, from $.143$ to $.100$. It also changes the estimated persistence from $.442$ to $.012$. These standard errors quantify precision under the maintained autoregressions. A single historical window cannot establish which slope is closer to the underlying persistence.

Same-quarter predictions provide a separate check on the lag restrictions. With one source and one lag, substituting the reconstructed innovation into the target equation imposes coefficients $g$ on current $Y_t$ and $-gb$ on lagged $Y_{t-1}$. An unrestricted regression (ARX) estimates these coefficients freely. At each of 92 evaluation dates we fit the GDP equation on the preceding window and the auxiliary equation on the dates specified by each method. Current auxiliary growth is observed for this comparison, and current GDP growth is held out. ARX uses GDP lags, current auxiliary growth and its lags. In real-time nowcasting the available information also depends on publication calendars and missing releases \citep{Giannone2008,Banbura2014}.

\begin{table}[htbp]\centering\small
\caption{GDP growth nowcast RMSE in percentage points on the same 92 quarters.}\label{tab:macro}
\begin{tabular}{lrrrrrrr}\toprule
Source&Order&Window&OLS&ARX&Split&Full&GLS\\\midrule
Consumption&1&30&0.575&0.483&0.546&0.546&0.542\\
Consumption&1&40&0.594&0.483&0.550&0.551&0.543\\
Consumption&1&60&0.582&0.449&0.526&0.529&0.518\\
Consumption&2&40&0.590&0.500&0.560&0.561&0.555\\
Investment&1&30&0.575&0.442&0.424&0.425&0.425\\
Investment&1&40&0.594&0.416&0.416&0.418&0.416\\
Investment&1&60&0.582&0.412&0.411&0.416&0.414\\
Investment&2&40&0.590&0.423&0.409&0.410&0.411\\
\bottomrule\end{tabular}
\end{table}

Consumption gives the clearest diagnostic. In the full-sample GDP AR(1), adding lagged consumption reduces the residual sum of squares by $12.8\%$; adding lagged investment reduces it by $0.9\%$. At order two these partial reductions are $16.3\%$ and $2.4\%$. The GDP AR(1) residual autocorrelations at lags one and two are $-.033$ and $.163$. Its fitted slope is $.253$ on the first half of the available regression dates and $.422$ on the second. The change in the GDP slope across subsamples and the explanatory power of lagged consumption both qualify the constant-coefficient, own-lag specification. The unrestricted consumption regression gives smaller errors across all four combinations of order and window. Investment gives a much closer comparison, with the ranking changing across windows.

The exercise uses an artificially shortened target history, and GDP includes consumption and investment as accounting components. The data contain neither release dates nor historical vintages. The reported errors therefore measure the performance of the fitted restriction conditional on observing the current auxiliary value. Establishing a gain before the GDP release would additionally require the vintage of each series available on that date.

\section{Conclusion}
An auxiliary series can improve estimation of an autoregressive coefficient even when its own persistence differs from that of the target. The shared innovation is useful because it removes noise from the target equation. Estimating that innovation puts some noise back, in an amount determined by the precision of the source fit and the relation between the lagged series. For one informative source the gain is strictly larger than the reconstruction cost as soon as all its observations are used. An earlier fit that cannot be updated has no such general guarantee.

For several sources the decisive choice can occur before the target regression is run. Separate fits ignore information about source coefficients contained in the other source equations. When the shocks are nearly collinear and their dynamics differ, the resulting loss can be arbitrarily large. Weighting the source equations by their innovation covariance restores the precision guarantee. Including the target equation has a distinct benefit: it supplies information about source-coefficient errors through the part of the weighted source lags left unexplained by the target lags. The covariance decomposition in Theorem~\ref{thm:order} gives both improvements on the same scale. Corollary~\ref{cor:conditioning} bounds the cost of separate fits in terms of the source innovation correlations and the fraction of source observations on the common dates.

These are pointwise results for stable, correctly specified, fixed-order autoregressions. In the simulations, a persistent target observed for only 30 dates is a case where the asymptotic covariance understates the sampling variance. In the GDP exercise, the longer consumption history is useful, yet allowing consumption lags to enter freely gives smaller same-quarter errors at every window and order examined. Together these observations delimit what the variance comparison can establish in an application: the choice of auxiliary fit can be justified within the model, while the restrictions on the dynamics still have to be examined in the data.

\section*{Conflict of interest}
The authors declare no conflicts of interest.

\appendix
\section{Identification from cross-innovation moments}\label{sec:ident}
Let $A(z)=1-\sum_{j=1}^p a_jz^j$ and write $A(z)^{-1}=\sum_{h\ge0}\psi_hz^h$, with $\psi_0=1$ and $\psi_h=0$ for $h<0$. Then $X_t=\sum_{h\ge0}\psi_h\xi_{t-h}$ in $L^2$.
\begin{proposition}[Cross-innovation identification]\label{prop:ident}
For every source $r$ and integer $h$,
\begin{equation}\label{eq:crossinnov}
 \mu_{r,h}:=\E(X_t\eta_{r,t-h})=\tau_r\psi_h\ind_{\{h\ge0\}}.
\end{equation}
Consequently, for $h\ge1$, $\mu_{r,h}=\sum_{j=1}^p a_j\mu_{r,h-j}$. Let $T_H$ be the $qH\times p$ matrix whose $(r,h)$ row is $(\mu_{r,h-1},\ldots,\mu_{r,h-p})$, $1\le h\le H$, where $H\ge p$. If $\tau\ne0$, then
\begin{equation}\label{eq:identbound}
 s_{\min}(T_H)\ge\frac{\|\tau\|_2}{1+\sum_{j=1}^p|a_j|}>0.
\end{equation}
\end{proposition}
\begin{proof}
Absolute summability of the causal filter and temporal independence imply
\[
 \E(X_t\eta_{r,t-h})=\sum_{\ell\ge0}\psi_\ell\E(\xi_{t-\ell}\eta_{r,t-h})
 =\tau_r\psi_h\ind_{\{h\ge0\}}.
\]
The identity $A(z)\sum_{h\ge0}\psi_hz^h=1$ proves the recursion. Let $J_p$ denote the lower-shift matrix and let $L_p=(\psi_{h-j})_{1\le h,j\le p}$. The triangular matrix $L_p$ has inverse $I_p-\sum_{j=1}^pa_jJ_p^j$ and hence
\[
 s_{\min}(L_p)=\|L_p^{-1}\|_{\op}^{-1}
 \ge\left(1+\sum_{j=1}^p|a_j|\right)^{-1}.
\]
The first $p$ rows corresponding to source $r$ equal $\tau_rL_p$. It follows that
$T_H^\top T_H\succeq\|\tau\|_2^2L_p^\top L_p$, yielding \eqref{eq:identbound}.
\end{proof}
This proposition explains why the target dynamics may be identified using innovations of sources with unrelated autoregressive coefficients. It does not imply that reconstructing these innovations is costless. For completeness, an empirical cross-moment diagnostic and a deterministic perturbation bound are given in Appendix~\ref{app:ident}.

\subsection{A perturbation bound for the cross-moment diagnostic}\label{app:ident}
For $1\le r\le q$ and $1\le h\le H$, let $\widehat\mu_{r,h}$ be sample counterparts of the population moments in \eqref{eq:crossinnov} formed from fitted auxiliary innovations. Let $\widehat T_H$ and $\widehat g$ collect their corresponding moment matrix and response vector, where $g=T_Ha$. For $\zeta\ge0$ define
\[
 \widehat a_{\mathrm{CM}}=(\widehat T_H^\top\widehat T_H+\zeta I_p)^{-1}
 \widehat T_H^\top\widehat g.
\]
This diagnostic is not recommended for efficient estimation, but it provides a direct measure of cross-innovation identification.
\begin{lemma}[Deterministic perturbation inequality]\label{lem:perturb}
Let $s_0=s_{\min}(T_H)>0$, $\Delta_T=\|\widehat T_H-T_H\|_{\op}$ and $\Delta_g=\|\widehat g-g\|_2$. If $\Delta_T<s_0$, then
\[
 \|\widehat a_{\mathrm{CM}}-a\|_2\le
 \frac{(\|T_H\|_{\op}+\Delta_T)(\Delta_g+\Delta_T\|a\|_2)+\zeta\|a\|_2}
 {(s_0-\Delta_T)^2+\zeta}.
\]
\end{lemma}
\begin{proof}
The normal equations and $g=T_Ha$ give
\[
 (\widehat T_H^\top\widehat T_H+\zeta I_p)
 (\widehat a_{\mathrm{CM}}-a)
 =\widehat T_H^\top\{(\widehat g-g)-(\widehat T_H-T_H)a\}-\zeta a.
\]
The norm of the right side is at most the numerator in the claimed inequality. By the singular-value perturbation inequality, $s_{\min}(\widehat T_H)\ge s_0-\Delta_T$, so the smallest eigenvalue of the matrix multiplying the estimation error is at least $(s_0-\Delta_T)^2+\zeta$. Division completes the proof.
\end{proof}
The lemma is deterministic and requires no mixing assumption. Concentration bounds for its empirical terms would require explicit conditions on the innovation distribution beyond autoregressive stability alone.

\section{A pointwise choice for a frozen source fit}\label{app:moments}
The two-stage procedure may be worse than target-only least squares when $m$ is short, especially with several sources. A conservative pointwise rule compares the traces of their estimated asymptotic covariance matrices. Write
$\Delta=\tr(V_{\mathrm{OLS}})-\tr(V_{\mathrm{split}})$ and
$\widehat\Delta=\tr(\widehat V_{\mathrm{OLS}})-\tr(\widehat V_{\mathrm{split}})$. Let $c_n\downarrow0$ with $\sqrt n\,c_n\to\infty$, for example $c_n=n^{-1/4}$, and set
\begin{equation}\label{eq:safe}
 \widehat a_{\mathrm{safe}}=
 \begin{cases}\widehat a_{\mathrm{split}},&\widehat\Delta>c_n,\\
 \widehat a_{\mathrm{OLS}},&\widehat\Delta\le c_n.
 \end{cases}
\end{equation}
\begin{corollary}[Pointwise asymptotic safeguard]\label{cor:safe}
Assume Theorem~\ref{thm:split}, $\kappa\in(0,\infty)$ and $|n/m-\kappa|=O(n^{-1/2})$. For every fixed data-generating process in this class, the rule \eqref{eq:safe} selects the estimator with smaller trace asymptotic covariance with probability tending to one, breaking ties in favor of OLS. Its limiting covariance trace is
$\min\{\tr(V_{\mathrm{OLS}}),\tr(V_{\mathrm{split}})\}$.
\end{corollary}
\begin{proof}
Lemma~\ref{lem:rates}, the OLS normal equations and expansion \eqref{eq:linearSplit} imply the rate
$\widehat\Delta-\Delta=O_P(n^{-1/2})$. If $\Delta>0$ the event $\widehat\Delta>c_n$ has probability tending to one; if $\Delta<0$ it has probability tending to zero. If $\Delta=0$, then $\widehat\Delta/c_n=O_P(n^{-1/2}/c_n)=o_P(1)$, so OLS is selected. In each case the selected estimator coincides with the corresponding fixed candidate with probability tending to one; its limit follows from Theorem~\ref{thm:split}.
\end{proof}
The selection guarantee is pointwise. The argument does not give uniform inference for local sequences approaching $\Delta=0$, where the selection probability can vary with the sequence. It is not a finite-sample oracle inequality, and a trace improvement does not imply matrix domination in every direction.

\begin{lemma}[Rates for empirical second moments]\label{lem:rates}
Under Assumption~\ref{ass:base}, let $F_t$ be any fixed linear combination of products of two coordinates of the vector
$(X_t,\ldots,X_{t-p},Y_t^{(1)},\ldots,Y_{t-p}^{(q)},\xi_t,\eta_t^\top)^\top$.
For any consecutive block of length $T\to\infty$,
\begin{equation}\label{eq:ratelemma}
 T^{-1}\sum_{t=1}^T(F_t-\E F_t)=O_P(T^{-1/2}).
\end{equation}
The assertion applies in particular to the second moments used in the variance estimators.
\end{lemma}
\begin{proof}
By stability, each coordinate $V_t$ in the statement has an absolutely summable causal representation $V_t=\sum_{j\ge0}c_j^\top U_{t-j}$ with $\|c_j\|\le Cr^j$ for some $0<r<1$; deterministic finite shifts are absorbed into the coefficients. Let $V_t^{[k]}=\sum_{j=0}^{k-1}c_j^\top U_{t-j}$. Minkowski's inequality yields
\[
 \|V_t-V_t^{[k]}\|_{L^4}\le C_1r^k,
 \qquad\sup_{k\ge1}\|V_t^{[k]}\|_{L^4}\le C_2.
\]
If $F_t=V_tW_t$ and $F_t^{[k]}=V_t^{[k]}W_t^{[k]}$, H\"older's inequality gives
\[
 \|F_t-F_t^{[k]}\|_{L^2}
 \le\|V_t-V_t^{[k]}\|_{L^4}\|W_t\|_{L^4}
 +\|V_t^{[k]}\|_{L^4}\|W_t-W_t^{[k]}\|_{L^4}
 \le C_3r^k.
\]
For $h\ge2$ choose $k=\lfloor h/2\rfloor$. Since $F_h^{[k]}$ depends only on innovations with dates strictly greater than zero, it is independent of $F_0$. Hence
\[
 |\Cov(F_0,F_h)|
 =|\Cov(F_0,F_h-F_h^{[k]})|
 \le2\|F_0\|_{L^2}\|F_h-F_h^{[k]}\|_{L^2}
 \le C_4r^{h/2}.
\]
Consequently the covariance sequence is absolutely summable. Stationarity implies
\[
 \E\left|T^{-1}\sum_{t=1}^T(F_t-\E F_t)\right|^2
 =T^{-2}\sum_{|h|<T}(T-|h|)\Cov(F_0,F_h)
 \le T^{-1}\sum_{h\in\mathbb Z}|\Cov(F_0,F_h)|=O(T^{-1}).
\]
Chebyshev's inequality proves \eqref{eq:ratelemma}. By stationarity the same estimate holds for any translated consecutive block of length $T$.
\end{proof}
\begin{proof}[Proof of the rate used in Corollary~\ref{cor:safe}]
The source normal equations and Lemma~\ref{lem:rates} imply $\widehat b_r-b_r=O_P(m^{-1/2})=O_P(n^{-1/2})$ if $n/m\to\kappa\in(0,\infty)$. The target normal equations and \eqref{eq:linearSplit} show $\widehat a_{\mathrm{split}}-a=O_P(n^{-1/2})$; the loading estimates have the same rate by \eqref{eq:splitexpansion}. Every population second moment entering $\widehat V_{\mathrm{OLS}}$ and $\widehat V_{\mathrm{split}}$ is estimated at rate $O_P(n^{-1/2})$. For instance, writing $\widehat\eta_{r,t}=\eta_{r,t}-D_{r,t}^\top(\widehat b_r-b_r)$ and expanding products gives
\[
 \left\|m^{-1}\sum_{t=-m+1}^0(\widehat\eta_{r,t}\widehat\eta_{s,t}
 -\eta_{r,t}\eta_{s,t})\right\|=O_P(m^{-1/2}),
\]
by Cauchy--Schwarz and bounded empirical lag moments. The covariance formulas are smooth functions of these moments on a neighborhood of the positive definite population matrices. Their first-order Taylor expansions, together with $|n/m-\kappa|=O(n^{-1/2})$, yield
$\widehat\Delta-\Delta=O_P(n^{-1/2})$.
\end{proof}

\section{Joint estimation and Gaussian information}\label{app:joint}
\begin{proof}[Proof of Theorem~\ref{thm:joint}]
\emph{Identification and consistency.} We first verify that the source equations identify $b$. For $v=(v_1^\top,\ldots,v_q^\top)^\top\in\R^{pq}$, suppose $v\ne0$ and choose the smallest lag $j_*$ for which at least one $v_{r,j_*}$ is nonzero. Choose $r$ with $v_{r,j_*}\ne0$. Component $r$ of $H_tv$ contains $v_{r,j_*}\eta_{r,t-j_*}$, while the remaining terms are measurable with respect to innovations strictly earlier than $t-j_*$. Since $\Sg\succ0$, its conditional variance is strictly positive. Thus $\E\|H_tv\|_2^2>0$ and
\[
 v^\top Kv=\E\{(H_tv)^\top\Sg^{-1}(H_tv)\}>0.
\]
This proof does not require the source lag vectors to be mutually independent.

Let $h=\beta-b$ and $\vartheta=(\alpha^\top,\beta^\top,g^\top)^\top$. At the true parameter,
$u_t(b)=\eta_t$ and $e_t(a,b,\gamma)=\varepsilon_t$. Since $u_t(\beta)=\eta_t-H_th$, we have
\begin{equation}\label{eq:sourcepop}
 \E\{u_t(\beta)^\top\Sg^{-1}u_t(\beta)\}=q+h^\top Kh.
\end{equation}
The target residual is
\[
 e_t(\alpha,\beta,g)
 =\varepsilon_t+(a-\alpha)^\top Z_t+(\gamma-g)^\top\eta_t+g^\top H_th.
\]
Its terms involving contemporaneous innovations are orthogonal to all lagged regressors, and $\E(\varepsilon_t\eta_t)=0$. Consequently, when $m/n\to\lambda$ the limit of the expected criterion difference divided by $n$ equals
\begin{equation}\label{eq:popgap}
 \frac{(\gamma-g)^\top\Sg(\gamma-g)}s
 +\frac1s\E\{(a-\alpha)^\top Z_t+g^\top H_th\}^2
 +(1+\lambda)h^\top Kh.
\end{equation}
Each term is nonnegative. Positive definiteness of $K$, $\Sg$ and $\Gp$ implies that equality holds only if $h=0$, $g=\gamma$ and $\alpha=a$. The empirical criterion converges uniformly over the compact parameter set to its population limit: it is a finite polynomial in $(\alpha,\beta,g)$ whose random coefficients are empirical second moments of stationary, integrable processes. The stationary ergodic theorem and consistency of the weights therefore yield consistency of any global minimizer.

\emph{Local equations.} For the local distribution, write $\theta=(a^\top,b^\top,\gamma^\top)^\top$ and consider half the negative weighted criterion as a quasi-log-likelihood. At the truth the normalized estimating scores of $a$ and $b$ are
\begin{align}\label{eq:scores}
 S_{a,n}&=\frac1{s\sqrt n}\sum_{t=1}^nZ_t\varepsilon_t,\\
 S_{b,n}&=\frac1{\sqrt n}\sum_{t=-m+1}^nH_t^\top\Sg^{-1}\eta_t
 -\frac1{s\sqrt n}\sum_{t=1}^nH_t^\top\gamma\varepsilon_t.\nonumber
\end{align}

The relevant slope block of the limiting negative Hessian is
\begin{equation}\label{eq:Iab}
 I_{ab}=\begin{pmatrix}
 \Gp/s&-C_\gamma/s\\[-1pt]
 -C_\gamma^\top/s&J/s+(1+\lambda)K
 \end{pmatrix}.
\end{equation}
Let $\vartheta=(\alpha^\top,\beta^\top,g^\top)^\top$, $\varpi=(s_0,\operatorname{vech}(\Sigma_0)^\top)^\top$, and let $(\vartheta_0,\varpi_0)$ denote the true parameter. Write
\[
 L_{n,m}(\vartheta;\varpi)=-\tfrac12Q_{n,m}(\alpha,\beta,g;s_0,\Sigma_0),
 \quad S_{n,m}=n^{-1/2}\partial_\vartheta L_{n,m},
 \quad\mathcal H_{n,m}=-n^{-1}\partial_\vartheta^2 L_{n,m}.
\]
The scores of $a$ and $b$ are displayed in \eqref{eq:scores}; the third score equals $S_{g,n}=(s\sqrt n)^{-1}\sum_{t=1}^n\eta_t\varepsilon_t$. Their negative expected derivative matrix is
\begin{equation}\label{eq:fullbread}
 \mathcal H_0=
 \begin{pmatrix}
  \Gp/s &-C_\gamma/s &0\\
  -C_\gamma^\top/s &J/s+(1+\lambda)K&0\\
  0&0&\Sg/s
 \end{pmatrix}.
\end{equation}
To see, for example, why the $a$--$b$ block is $-C_\gamma/s$, note that $\partial_b e_t(\vartheta_0)=H_t^\top\gamma$ whereas $\partial_a e_t(\vartheta_0)=-Z_t$. The expectations of terms containing a single current innovation vanish by temporal independence and centering. The $b$--$b$ block has the sum of $J/s$, contributed by the target conditional regression, and $(1+\lambda)K$, contributed by source observations during $m+n$ dates. Other cross-blocks with $g$ vanish because $\E Z_t=\E H_t=0$ and contemporaneous innovations are orthogonal to the past.

For precision about the non-Gaussian covariance, put
\[
 D_g=s^{-2}\E(\eta_t\eta_t^\top\varepsilon_t^2).
\]
At a fixed date in the common period, the martingale score increment in block coordinates $(a,b,g)$ is
\[
 w_t=\begin{pmatrix}
 Z_t\varepsilon_t/s\\
 H_t^\top\Sg^{-1}\eta_t-H_t^\top\gamma\varepsilon_t/s\\
 \eta_t\varepsilon_t/s
 \end{pmatrix}.
\]
At historical dates only the source-equation component $H_t^\top\Sg^{-1}\eta_t$ is present. Independence of $U_t$ from $\mathcal F_{t-1}$ gives, on averaging the conditional covariances, the limit
\begin{equation}\label{eq:meat}
 \mathcal V_0=
 \begin{pmatrix}
  \Gp/s &-C_\gamma/s &0\\
  -C_\gamma^\top/s &J/s+(1+\lambda)K&0\\
 0&0&D_g
 \end{pmatrix}.
\end{equation}
For completeness, the $a$--$g$ conditional block at date $t$ is $Z_t\E(\varepsilon_t^2\eta_t^\top)/s^2$; its average converges to zero because $\E Z_t=0$. The $b$--$g$ block is likewise a linear combination of $H_t$ and therefore has zero limiting average. These blocks need not vanish at each date when the innovation distribution is asymmetric. The relevant sums converge to zero by ergodicity, which is why no Gaussian third-moment argument is needed. All other entries of \eqref{eq:meat} depend only on $\E\eta_t\eta_t^\top=\Sg$, $\E\varepsilon_t^2=s$ and $\E\eta_t\varepsilon_t=0$.

Choose $0<\nu\le\delta/2$. Each coordinate of the score increments is a product of lagged variables or of two current innovations. H\"older's inequality, the finite $(4+\delta)$th moment of $U_0$, and geometric decay of causal coefficients imply finite $(2+\nu)$th moments. Since $m+n=O(n)$, the conditional Lindeberg sum satisfies for every $c>0$
\[
 \frac1n\sum_{t=-m+1}^{n}
 \E\{\|w_t\|^2\ind_{\{\|w_t\|>c\sqrt n\}}\mid\mathcal F_{t-1}\}
 \le \frac{1}{c^\nu n^{\nu/2}}\frac1n\sum_{t=-m+1}^{n}
 \E(\|w_t\|^{2+\nu}\mid\mathcal F_{t-1})=o_P(1),
\]
where the first and third coordinates of $w_t$ are zero on historical dates and the second is the source-equation score. The multivariate martingale central limit theorem therefore gives
\begin{equation}\label{eq:scoreclt}
 S_{n,m}(\vartheta_0;\varpi_0)\Rightarrow N(0,\mathcal V_0).
\end{equation}

To pass from the score to the estimator, we need convergence of the Hessian also at intermediate parameter values. Each coordinate of $\mathcal H_{n,m}(\vartheta;\varpi)$ is a finite polynomial in the candidate mean parameters whose coefficients are averages of polynomials in the observed series and their fixed lag vectors. On a compact neighborhood of the true parameter, with $s_0$ and the eigenvalues of $\Sigma_0$ bounded away from zero, these coefficient maps and their first parameter derivatives are bounded by constants times a finite sum of integrable empirical moments. The ergodic theorem gives the probability limit of each coefficient, and hence
\[
 \mathcal H_{n,m}(\vartheta_0;\varpi_0)\xrightarrow{P}\mathcal H_0,
 \qquad\sup_{\|\vartheta-\vartheta_0\|\le\epsilon,\ \|\varpi-\varpi_0\|\le\epsilon}
 \|\partial_{(\vartheta,\varpi)}\mathcal H_{n,m}(\vartheta;\varpi)\|=O_P(1)
\]
for sufficiently small fixed $\epsilon>0$. By the mean-value inequality, for every deterministic sequence $\delta_n\downarrow0$,
\begin{equation}\label{eq:hessuniform}
 \sup_{\|\vartheta-\vartheta_0\|\le\delta_n,\ \|\varpi-\varpi_0\|\le\delta_n}
 \|\mathcal H_{n,m}(\vartheta;\varpi)-\mathcal H_0\|_{\op}=o_P(1).
\end{equation}
The required moment expectations exist under Assumption~\ref{ass:base}. No mixing condition on the state vector is invoked.

It remains to show why the pilot weights affect neither \eqref{eq:scoreclt} nor the leading Hessian. From the source normal equations and the ergodic theorem, $\widehat b_r-b_r=o_P(1)$. Expanding the historical residual covariance using $\widehat\eta_{r,t}=\eta_{r,t}-D_{r,t}^\top(\widehat b_r-b_r)$ gives $\widehat\Sigma\to_P\Sg$. The second-step estimator is consistent by its normal equations and $m,n\to\infty$; its squared residual mean gives $\widehat s\to_Ps$. At the true mean parameter, the $a$ score difference due to using $\widehat s$ equals
\[
 (\widehat s^{-1}-s^{-1})n^{-1/2}\sum_{t=1}^nZ_t\varepsilon_t=o_P(1),
\]
since the normalized martingale sum is $O_P(1)$. The source score has the analogous factor $(\widehat\Sigma^{-1}-\Sg^{-1})$ multiplying a normalized martingale sum over $m+n=O(n)$ dates. The $g$ score is controlled in the same manner. Thus
\begin{equation}\label{eq:pilotScore}
 S_{n,m}(\vartheta_0;\widehat\varpi)-S_{n,m}(\vartheta_0;\varpi_0)=o_P(1).
\end{equation}

By the population gap \eqref{eq:popgap} and uniform convergence, the global minimizer $\widehat\vartheta$ is consistent and is eventually in the interior of its parameter set. It satisfies the score equation. The fundamental theorem of calculus then gives
\[
 0=S_{n,m}(\vartheta_0;\widehat\varpi)
 -\left\{\int_0^1\mathcal H_{n,m}(\vartheta_0+u(\widehat\vartheta-\vartheta_0);\widehat\varpi)\,du\right\}
 \sqrt n(\widehat\vartheta-\vartheta_0).
\]
Consistency permits a deterministic $\delta_n\downarrow0$ slowly enough that the integration path and pilot weights lie within the neighborhoods in \eqref{eq:hessuniform} with probability tending to one. Since $\mathcal H_0$ is positive definite (the quadratic form of its slope block is displayed in \eqref{eq:pd}), \eqref{eq:scoreclt}--\eqref{eq:pilotScore} give
\begin{equation}\label{eq:jointlin}
 \sqrt n(\widehat\vartheta-\vartheta_0)
 =\mathcal H_0^{-1}S_{n,m}(\vartheta_0;\varpi_0)+o_P(1).
\end{equation}
Equations \eqref{eq:fullbread}--\eqref{eq:meat} show that the $(a,b)$ covariance block in the sandwich $\mathcal H_0^{-1}\mathcal V_0\mathcal H_0^{-1}$ equals $I_{ab}^{-1}$, while the $g$ block can differ from the inverse of its Hessian block. The first two block rows give the common leading term used in the proof of Theorem~\ref{thm:order}.

For any $u\in\R^p$ and $v\in\R^{pq}$,
\begin{equation}\label{eq:pd}
 (u^\top,v^\top)I_{ab}(u^\top,v^\top)^\top
 =s^{-1}\E\{u^\top Z_t-\gamma^\top H_tv\}^2
 +(1+\lambda)\E\{(H_tv)^\top\Sg^{-1}(H_tv)\}>0
\end{equation}
unless $u=v=0$. Taking the Schur complement of the lower-right block of $I_{ab}$ gives $A_\lambda/s\succ0$ and the $a$ block of $I_{ab}^{-1}$ is $sA_\lambda^{-1}$, proving \eqref{eq:jointCLT}.

\emph{Variance comparison.} For the first inequality in \eqref{eq:jointdominance}, $A_\lambda\preceq\Gp$ follows directly from \eqref{eq:AM}. For the other inequality, write $\xi_t=\gamma^\top\eta_t+\varepsilon_t$ and let $Z_t^{(\eta)}$ be the lag vector obtained by filtering $\gamma^\top\eta_t$ through the same target autoregressive inverse. More explicitly, write $Z_t=\sum_{j\ge1} f_j\xi_{t-j}$ with vector filter coefficients $f_j$. Then $Z_t^{(\eta)}=\sum_{j\ge1}f_j\gamma^\top\eta_{t-j}$. Its covariance is $(\gamma^\top\Sg\gamma)\sum_j f_j f_j^\top$, whereas $\Gp=\sx\sum_j f_j f_j^\top$. The remaining component $\sum_j f_j\varepsilon_{t-j}$ is orthogonal to all source lags. Thus
\begin{equation}\label{eq:partiallag}
 \Var(Z_t^{(\eta)})=R_\eta^2\Gp,
 \qquad\Cov(Z_t^{(\eta)},H_t^\top\gamma)=C_\gamma.
\end{equation}
The covariance matrix of the stacked columns $Z_t^{(\eta)}$ and $H_t^\top\gamma$ is positive semidefinite, hence
$\begin{psmallmatrix}R_\eta^2\Gp&C_\gamma\\C_\gamma^\top&J\end{psmallmatrix}\succeq0$. Since $M_\lambda=J+s(1+\lambda)K\succeq J$ and $M_\lambda\succ0$, the Schur complement gives
\[
 C_\gamma M_\lambda^{-1}C_\gamma^\top\preceq R_\eta^2\Gp,
 \qquad A_\lambda\succeq(1-R_\eta^2)\Gp=\frac{s}{\sx}\Gp.
\]
Inversion reverses the Loewner order and proves $V_{\mathrm{joint}}\preceq\sx\Gp^{-1}$.

\emph{Information under Gaussian innovations.} The Gaussian transition log likelihood adds to $L_{n,m}$ the normalizing terms $-\tfrac n2\log s_0-\tfrac{n+m}{2}\log\det\Sigma_0$. The covariance nuisance scores are centered quadratic forms in the current Gaussian innovations. Their covariance with the mean-parameter scores vanishes: terms linear in centered lag regressors have mean zero, and cross-moments of odd total order in centered Gaussian innovations are zero. The information of $s_0$ is $1/(2s^2)$ per target observation; for symmetric covariance directions $A,B$, the $\Sigma_0$ information, normalized by $n$, is $\tfrac{1+\lambda}{2}\tr(\Sg^{-1}A\Sg^{-1}B)$. This factorization into marginal and conditional Gaussian densities is the same principle used for incomplete multivariate normal observations by \citet{Anderson1957}. Here the initial target lags are observed only at the junction of the two time blocks.

To account for the two boundaries, let $A$ be the target companion matrix, $e$ its first coordinate vector and $x_t=(X_t,\ldots,X_{t-p+1})^\top$. The stationary Gaussian density of all observations factors into the density of the initial source state, the earlier source transitions, the conditional density of $x_0$ given the entire earlier source record, and the common-period transitions. Only the two boundary densities are omitted by the transition likelihood. To bound their contribution, condition first on the initial source state at $-m$. Write $\mu_-,P_-$ for the conditional mean and covariance of $x_{-m}$. All earlier source residuals after $-m$ are now observed. Independence over time and Gaussian projection give the conditional mean and covariance of $x_0$ explicitly:
\[
 A^m\mu_-+\sum_{j=0}^{m-1}A^je\,\gamma^\top u_{-j}(b),\qquad
 A^m P_-(A^m)^\top+s\sum_{j=0}^{m-1} A^jee^\top(A^j)^\top .
\]
Locally in the stable parameter space the initial joint covariance is a convergent companion-matrix series, differentiable term by term. Its diagonal principal blocks are nonsingular because the joint innovation covariance is positive definite. The mean $\mu_-$ is linear in the observed initial source state. Powers of $A$ and their first derivatives are bounded uniformly by $C r^j$ for some $r<1$ (enlarging $r$ absorbs the derivative's polynomial factor). Derivatives of the displayed conditional mean are therefore bounded in $L^2$ uniformly in $m$, also when differentiating the observed residuals $u_{-j}(b)$. The same geometric envelope bounds their local suprema in probability. The conditional covariance has bounded derivatives and a uniformly positive lower eigenvalue for $m\ge p$: the $p$ columns $e,Ae,\ldots,A^{p-1}e$ form a nonsingular triangular controllability matrix. Thus both Gaussian boundary log densities have locally $O_P(1)$ derivatives. Under $n^{-1/2}$ local perturbations their log ratios are $o_P(1)$.

Let $\Delta_n$ be the score of the full transition log likelihood divided by $\sqrt n$ and let $I$ be its limiting covariance, including the covariance-parameter blocks above. Taylor expansion for a fixed displacement $h/\sqrt n$ yields $h^\top\Delta_n-h^\top I h/2+o_P(1)$. Indeed the score CLT above extends to the centered Gaussian quadratic covariance scores by the same martingale argument; their conditional covariances average to the information blocks just computed. On a closed neighborhood inside the positive definite cone all third derivatives divided by $n$ are bounded by a constant times one plus empirical second moments over the two blocks, hence are $O_P(1)$ for finite $\lambda$. The boundary terms have vanishing local log ratios, so the same expansion holds for the observed experiment. Thus the efficient information for $(a,b)$ is $I_{ab}$, and the information after eliminating unknown $b$ is the Schur complement $A_\lambda/s$. The resulting bound for $a$ is $sA_\lambda^{-1}$ and is attained by the proposed joint estimator.
\end{proof}

\bibliographystyle{plainnat}
\bibliography{references}
\end{document}